\documentclass[12pt,reqno]{amsart}
\usepackage[T1]{fontenc}
\usepackage[utf8]{inputenc}
\usepackage{lmodern}
\usepackage[margin=30mm]{geometry}
\usepackage{amsmath,amssymb,amsthm,mathtools,mathrsfs}
\usepackage{enumitem,needspace}
\usepackage[expansion=false]{microtype}
\usepackage{dsfont,cite}
\usepackage[bookmarksnumbered,colorlinks,linkcolor=blue,anchorcolor=blue,citecolor=blue,urlcolor=blue,plainpages]{hyperref}

\numberwithin{equation}{section}

\newtheorem{theorem}{Theorem}[section]
\newtheorem{proposition}[theorem]{Proposition}
\newtheorem{lemma}[theorem]{Lemma}
\newtheorem{corollary}[theorem]{Corollary}

\theoremstyle{definition}

\theoremstyle{remark}

\theoremstyle{plain}
\allowdisplaybreaks[1]

\title{Polynomial Carleson operators on quantum Euclidean spaces}

\author[C. Pang]{Changbao Pang}
\address{%
	School of Mathematical Sciences\\
	Shanxi Normal University\\
	Taiyuan, 030031\\
	China}
\email{cbpangmath@sxnu.edu.cn}

\author[M. Wang]{Maofa Wang}
\address{%
	School of Mathematics and Statistics\\
	Wuhan University\\
	Wuhan, 430072\\
	China}
\email{mfwang.math@whu.edu.cn}

\author[Y. Wang]{Yanjiao Wang}
\address{%
	School of Mathematical Sciences\\
	Shanxi Normal University\\
	Taiyuan, 030031\\
	China}
\email{226109022@sxnu.edu.cn}

\author[B. Xu]{Bang Xu}
\address{%
	School of Mathematical Sciences\\
	Xiamen University\\
	Xiamen, 361005\\
	China}
\email{bangxu@xmu.edu.cn}

\date{December 27, 2026}

\thanks{C. Pang was supported by National Natural Science Foundation of China (Grant No. 12301153). M. Wang was supported by National Natural Science Foundation of China (Grant No. 12571145). B. Xu was supported by National Natural Science Foundation of China (Grant No. 12501172).}

\begin{document}

\begin{abstract}
We establish a maximal inequality for polynomially modulated singular integrals on quantum Euclidean spaces. The kernel is homogeneous of degree $-n$ with a mean-zero angular part of class $C^1$. The inequality holds in $L_p(\ell_\infty)$ for $1<p<\infty$, jointly in both truncation radii and all coefficients of real polynomials of bounded degree without constant or linear terms. The bound is independent of the deformation matrix and extends to strongly continuous trace-preserving actions of $\mathbb R^n$ on semifinite von Neumann algebras. We also prove norm convergence for each fixed phase and a maximal inequality for the principal values on quantum Euclidean spaces.
\end{abstract}

\maketitle

\begingroup
\footnotesize
\setlength{\baselineskip}{10.8pt}
\tableofcontents
\endgroup

\section{Introduction}

Consider the singular integrals with kernels $\exp(2\pi{\rm i}P(y))K(y)$, where $P$ runs through the real polynomials of degree at most a given integer. In the polynomial Carleson problem one takes the supremum of the moduli of the corresponding singular integrals with respect to the coefficients of $P$. For linear polynomials we are led to the classical problem of almost everywhere convergence of Fourier series treated by Carleson \cite{C1966} and, in several variables, by Sjölin \cite{S1971}. For polynomials having no linear terms, Stein and Wainger \cite{SW2001} proved the maximal inequality. We refer to the work of Lie and Zorin-Kranich \cite{L2017,L2020,Z2021} for the case where the linear part is arbitrary. If the polynomial is kept fixed, norm estimates and sparse bounds for the oscillatory singular integral can be found in \cite{LS2017,RS1987}.

A related question concerns polynomial modulations of singular Radon transforms along curves and surfaces. We refer to \cite{AMPY2024,GPRY2017,PY2019} for quadratic hypersurfaces, monomial curves in the plane and the paraboloid, respectively. See \cite{B2024,BVJST2025} for singular Radon transforms with anisotropic dilations and for Carleson operators on doubling metric measure spaces. On the integer lattice the quadratic case, radial phases and the analogue of the Stein--Wainger theorem have been studied in \cite{K2024,KL2017,KR2022,KR2023}. See also \cite{IW2006,MST2019} for discrete singular Radon transforms.

The purpose of the present paper is to obtain an analogue of the Stein--Wainger theorem on quantum Euclidean spaces. Singular integrals on these spaces were studied by González-Pérez, Junge and Parcet \cite{GJP2021}. Concerning maximal inequalities, we mention the result of Hong, Lai and Xu \cite{HLX2023} for truncations of singular integrals with operator-valued input. We wish to take the supremum over the coefficients of the polynomial and the two radii of truncation. As even two positive operators need not have a least upper bound, we shall use the noncommutative maximal norm.

Fix integers $n,D\geq2$. Given a real antisymmetric $n\times n$ matrix $\theta$, we consider the von Neumann algebra $L_\infty(\mathbb R^n_\theta)$ generated by the Weyl operators $U_\theta(\xi)$, $\xi\in\mathbb R^n$. This algebra is equipped with its canonical normal semifinite faithful trace $\tau_\theta$ (cf. Section \ref{sec:quantum-setup}). For $1\leq p<\infty$, put
$$
L_p(\mathbb R^n_\theta):=L_p(L_\infty(\mathbb R^n_\theta),\tau_\theta).
$$
The corresponding norm is denoted by $\|\cdot\|_p$ and the operator norm by $\|\cdot\|_\infty$. Recall that the translations $\sigma_y$, $y\in\mathbb R^n$, are defined by
$$
\sigma_y(U_\theta(\xi))=\exp(-{\rm i}\langle y,\xi\rangle)U_\theta(\xi).
$$
The translations are trace-preserving $*$-automorphisms and form a strongly continuous group of isometries on $L_p(\mathbb R^n_\theta)$ for $p<\infty$. When $\theta=0$, the Fourier representation described in Section \ref{sec:quantum-setup} carries $\sigma_y$ into $F\mapsto F(\cdot+y)$. Reflection in the spatial variable gives the usual translation $F\mapsto F(\cdot-y)$.

Let $\mathcal M$ be a von Neumann algebra with a faithful normal semifinite trace. Recall that the maximal space $L_p(\mathcal M;\ell_\infty(I))$ is defined for an arbitrary index set $I$ and $1<p<\infty$. A family $(x_i)_{i\in I}$ belongs to this space if we can write $x_i=uz_i v$ for all $i\in I$, with $u,v\in L_{2p}(\mathcal M)$ and a bounded family $(z_i)_{i\in I}$ in $\mathcal M$. The two outer factors are common to the whole family. The norm is given by
\begin{equation}\label{eq:maximal-norm}
\|(x_i)_{i\in I}\|_{L_p(\mathcal M;\ell_\infty(I))}
=\inf_{x_i=uz_i v}\|u\|_{L_{2p}(\mathcal M)}\sup_{i\in I}\|z_i\|_{\mathcal M}\|v\|_{L_{2p}(\mathcal M)},
\end{equation}
where the infimum runs over all such factorizations. We refer to \cite[Section 2 and Remark 2.4]{JX2007} for this definition. We suppress $I$ whenever the index set is clear. In the commutative case the norm reduces to the $L_p$ norm of the essential supremum of the absolute values of the family.

Denote by $dS$ the surface measure on the unit sphere $\mathbb S^{n-1}$. Throughout the paper our kernel is of the form
\begin{equation}\label{eq:kernel}
K(y):=|y|^{-n}\Omega(y/|y|),\quad\forall y\ne0,
\end{equation}
where the angular part $\Omega$ is allowed to be complex-valued and satisfies
$$
\Omega\in C^1(\mathbb S^{n-1})\quad\text{and}\quad\int_{\mathbb S^{n-1}}\Omega(\omega)dS(\omega)=0.
$$
To describe the class of phases, put $\mathbb N=\{1,2,\ldots\}$ and $\mathbb N_0=\mathbb N\cup\{0\}$. For a multi-index $\alpha\in\mathbb N_0^n$ we use the notation $|\alpha|:=\sum_{j=1}^n\alpha_j$ and $y^\alpha:=\prod_{j=1}^n y_j^{\alpha_j}$. Let
$$
\Gamma_D:=\{\alpha\in\mathbb N_0^n:2\leq|\alpha|\leq D\}.
$$
For every vector of real coefficients $a\in\mathbb R^{\Gamma_D}$ we consider the polynomial
$$
P_a(y):=\sum_{\alpha\in\Gamma_D}a_\alpha y^\alpha.
$$
Adding a constant to the phase multiplies each integral by a unimodular scalar. Multiplying the middle factors in the above factorization by these scalars leaves their norms unchanged. We shall use the assumption that the linear part vanishes in Subsection \ref{sec:correlations}.

Write $e(t):=\exp(2\pi{\rm i}t)$, $t\in\mathbb R$. Given $x\in L_p(\mathbb R^n_\theta)$, $1\leq p<\infty$, we define for $0<\varepsilon<R<\infty$
\begin{equation}\label{eq:general-operator}
C^\theta_{a;\varepsilon,R}x
:=\int_{\varepsilon<|y|<R}e(P_a(y))K(y)\sigma_y(x)dy.
\end{equation}
On this annulus the integrand is norm continuous by the strong continuity of translations. Since the translations are isometries, we obtain, using polar coordinates,
\begin{align*}
\int_{\varepsilon<|y|<R}|K(y)|\|\sigma_y(x)\|_pdy
=&\|x\|_p\int_{\mathbb S^{n-1}}|\Omega(\omega)|dS(\omega)\int_\varepsilon^R\frac{dr}{r}\\
=&\|x\|_p\|\Omega\|_{L_1(\mathbb S^{n-1})}\log(R/\varepsilon)<\infty.
\end{align*}
Consequently, \eqref{eq:general-operator} is well defined as a Bochner integral.
We write $A\lesssim_{\alpha_1,\ldots,\alpha_k}B$ if $A\leq CB$ with a constant $C$ depending only on the parameters indicated by the subscripts.

We can now state our first result. The estimate is for the entire family in \eqref{eq:general-operator}, including both radii of truncation.

\begin{theorem}\label{thm:general-maximal}
For $1<p<\infty$ and every $x\in L_p(\mathbb R^n_\theta)$ we have
\begin{equation}\label{eq:main-bound}
\|(C^\theta_{a;\varepsilon,R}x)_{a\in\mathbb R^{\Gamma_D},\ 0<\varepsilon<R<\infty}\|_{L_p(\mathbb R^n_\theta;\ell_\infty)}\lesssim_{n,D,p}\|\Omega\|_{C^1(\mathbb S^{n-1})}\|x\|_p.
\end{equation}
The implicit constant is independent of $\theta$.
\end{theorem}

Let us first consider the case $\theta=0$. Stein and Wainger \cite[Theorem 2 and the subsequent remark]{SW2001} proved the scalar $L_p$ maximal inequality for the principal values associated with polynomials having no linear terms. Zorin-Kranich \cite[Theorem 1.4]{Z2021} allows both radii of truncation to vary and imposes no restriction on the linear part of the polynomial. To see how his theorem applies to \eqref{eq:general-operator}, use the reflected convention for translations and make the change of variables $z=s-y$ at the point $s$. The new phase $P_a(s-z)$ is a polynomial in $z$ of degree at most $D$. The kernel satisfies the required size and regularity conditions by \eqref{eq:kernel-size}. The uniform $L_2$ bound for the sharp truncations follows from Lemma \ref{lem:fixed-cz} and the $L_1$ bound for the difference of the sharp and smooth kernels.

Theorem \ref{thm:general-maximal} treats the class of phases considered by Stein and Wainger. It gives a common factorization for all the sharp truncations and all these phases, uniformly in $\theta$.

More generally, we obtain the same bound for any action of $\mathbb R^n$ by trace-preserving normal $*$-automorphisms on semifinite von Neumann algebras, provided its orbits are strongly continuous on $L_p$ for every finite $p$. We deduce this assertion in Corollary \ref{cor:action-maximal} by applying Hong's noncommutative version \cite[Theorem 3.1 and Remark 3.5, arXiv version]{H2020} of the transference principle of Calder\'on \cite{C1968}.

For the second result we return to quantum Euclidean spaces and let the inner and outer radii tend to zero and infinity, respectively. Consider first a Schwartz element. By the cancellation of the kernel we may subtract this element from its modulated translate on each annulus. We estimate the difference between the element and its translate by means of the first derivatives. As for the modulation, we have, for fixed $a$ and $|y|\leq1$,
$$
|e(P_a(y))-1|\leq2\pi|P_a(y)|\leq2\pi\sum_{\alpha\in\Gamma_D}|a_\alpha||y|^{|\alpha|}
\leq2\pi|y|^2\sum_{\alpha\in\Gamma_D}|a_\alpha|.
$$
It follows that $(e(P_a)-1)K$ is locally integrable at the origin. For the integral at infinity, an estimate for the Poisson semigroup suffices and the bound is independent of the coefficients. We then apply Theorem \ref{thm:general-maximal} to obtain convergence by density.

\begin{theorem}\label{thm:general-pv}
Let $1<p<\infty$ and $x\in L_p(\mathbb R^n_\theta)$. For every fixed $a\in\mathbb R^{\Gamma_D}$, the net $C^\theta_{a;\varepsilon,R}x$ converges in $L_p(\mathbb R^n_\theta)$. Denote by $C_a^\theta x$ its limit as $\varepsilon\downarrow0$ and $R\uparrow\infty$ independently. Then
$$
\|(C_a^\theta x)_{a\in\mathbb R^{\Gamma_D}}\|_{L_p(\mathbb R^n_\theta;\ell_\infty)}
\lesssim_{n,D,p}\|\Omega\|_{C^1(\mathbb S^{n-1})}\|x\|_p.
$$
\end{theorem}

We indicate the main ideas of the proof of Theorem \ref{thm:general-maximal}. Following Stein and Wainger \cite[Section 5]{SW2001}, we decompose the kernel into dyadic pieces. On the piece of scale $2^j$ we make the change of variables $y=2^ju$. The polynomial $P_a(2^ju)$ has coefficient norm $V_j(a):=\sum_{\alpha\in\Gamma_D}|a_\alpha|2^{j|\alpha|}$. As all the monomials have degree at least two, $V_{j+1}(a)\geq4V_j(a)$. Thus for a fixed nonzero polynomial at most one of these norms lies between any given positive number and twice that number.

On the annuli for which this norm is less than one we subtract the unmodulated kernel. The error is dominated by a positive averaging kernel multiplied by a constant times the coefficient norm. The geometric growth of these norms gives the required summability. For the unmodulated part the sum telescopes. It remains to estimate smooth truncations, for which we use the theorem of Hong, Lai and Xu \cite[Theorem 1.5(i)]{HLX2023} together with Hong's transference theorem \cite[Theorem 3.1 and Remark 3.5, arXiv version]{H2020}.

For the remaining terms we recall an observation of Stein and Wainger \cite[Lemma 4.1 and Corollary 4.1]{SW2001}. Let $r\leq|\nu|,|\mu|\leq2r$, $r\geq1$. On changing variables in the correlation integral we get the polynomial $P_\nu(u)-P_\mu(hu-z)$, where $h$ is the ratio of the smaller scale to the larger one and $z$ denotes the translation divided by the larger scale. Each nonconstant coefficient of the second polynomial contains a positive power of the ratio. As the normalized translation stays bounded on the support of the correlation, the sum of the moduli of these coefficients is at most half the coefficient norm of the first polynomial whenever the ratio is sufficiently small. If the two scales are comparable, cancellation between the coefficients of like degree may occur. We use here the fact that neither polynomial before translation has a linear term. In fact, the vector of linear coefficients of the difference is $-h\nabla P_\mu(-z)$. Thus it suffices to exclude a sublevel set of the gradient of the polynomial at the larger scale. The same set will do for all the polynomials at the smaller scale.

We now come to the $TT^*$ argument. The linearization used in \cite[proof of Theorem 1]{SW2001} would require a pointwise choice of the parameters. By Junge and Xu's duality theorem \cite[Proposition 2.1]{JX2007} and polarization, we may work instead with the following $L_2$ estimate for adjoints.

Let $(T_i)_i$ be a finite family of convolutions with modulated annular kernels $f_i$ in the above range. Suppose the common rescaled amplitude is supported in the ball of radius two and has $C^1$ norm at most one. For $g_i\in L_2(\mathbb R^n_\theta)$ positive, put $G=\sum_i g_i$. By the correlation estimate, $f_i*\widetilde f_j$, where $\widetilde f_j(y)=\overline{f_j(-y)}$, is bounded in modulus by a constant times $B_i+B_j$. Each $B_i$ is even, nonnegative and depends only on the parameters of $f_i$. Let $B_i^\sigma$ denote convolution with $B_i$. By $\tau_\theta(g_i\sigma_y(g_j))\geq0$, we have
$$
\Big\|\sum_i T_i^*g_i\Big\|_2^2
\lesssim_{n,D}\sum_{i,j}\tau_\theta\big(g_i(B_i+B_j)^\sigma g_j\big)
=2\sum_i\tau_\theta(g_i B_i^\sigma G).
$$
Indeed, the kernel $B_i$ is even. Thus the second double sum is equal to the first one by a change of sign in the variable of integration and an interchange of indices. In the first double sum the kernel is independent of $j$.

The advantage of performing this summation is that we are now averaging the same element $G$ for every choice of the parameters. Up to a dimensional constant each of the majorizing kernels consists of two parts. One is a multiple of the normalized characteristic function of a ball, with a coefficient which already has the desired decay. The other is obtained by restricting the normalized characteristic function to the exceptional set. For the latter we use the operator Jensen inequality \cite[Theorem 2.1(ii)]{HP2003} before applying the Poisson maximal inequality \cite[Corollary 4.6]{JX2007}. In this way we can dominate all these averages simultaneously with a gain depending on the measure of the exceptional set (Lemma \ref{lem:small-set-maximal}). This gives the $L_2$ bound with the factor $r^{-1/(12n(D-1))}$. We then interpolate with the uniform $L_q$ bound and sum over the dyadic ranges. The passage to sharp truncations in Theorem \ref{thm:general-maximal} requires only two additional Poisson averages.

For Theorem \ref{thm:general-pv} we first consider a Schwartz element $x$. Spherical cancellation allows us to subtract this element from its translates on the inner annuli. On the outer annuli we use the Weyl coefficient formula to estimate the Poisson averages $\mathsf P_t^\sigma$. We obtain $\|\mathsf P_t^\sigma x\|_\infty\lesssim_n t^{-n}\|x\|_1$. Together with preservation of the trace, this yields a summable bound on the outer annuli, uniform in the phase. We then use the joint maximal inequality twice, first to extend convergence by density to $L_p$ for each fixed phase, and finally to bound the family of limits by considering finite sets of phases.

In Section \ref{sec:quantum-setup} we recall the Fourier representation of quantum Euclidean spaces and the action of translations. Section \ref{sec:positive-estimates} contains the positive maximal inequalities, the transference principle and the estimates and convergence results for the unmodulated kernel. We prove the oscillatory maximal inequality in Section \ref{sec:scalar-estimates}. In Section \ref{sec:assembly} we sum over the annuli and pass to sharp truncations to prove Theorem \ref{thm:general-maximal} and its extension to trace-preserving actions. Section \ref{sec:limits} is devoted to the proof of Theorem \ref{thm:general-pv}.

\bigskip
\section{Quantum Euclidean spaces and translation operators}\label{sec:quantum-setup}

We recall some facts about quantum Euclidean spaces and fix our notation. We shall need both the Fourier multiplier formula for convolution with a scalar kernel and the formulas for products and adjoints of the corresponding operators in terms of translations.

\subsection{Weyl operators, the trace and the Fourier transform}

Let $\theta$ be a real antisymmetric $n\times n$ matrix. We adopt the convention of McDonald, Sukochev and Xiong \cite[Section 2.2.2]{MSX2020} and write $U_\theta(\xi)$ for the operator on $L_2(\mathbb R^n)$ given by
$$
(U_\theta(\xi)u)(z):=\exp\big(-\frac{{\rm i}}{2}\langle\xi,\theta z\rangle\big)u(z-\xi),\quad\forall\xi\in\mathbb R^n.
$$
Being the product of a modulation and a translation, $U_\theta(\xi)$ is unitary. Both factors depend strongly continuously on $\xi$, and so does their product. Since $\theta$ is antisymmetric, we have
$$
\langle\xi,\theta z\rangle+\langle\eta,\theta(z-\xi)\rangle
=\langle\xi+\eta,\theta z\rangle+\langle\xi,\theta\eta\rangle.
$$
Consequently,
\begin{align*}
(U_\theta(\xi)U_\theta(\eta)u)(z)
=&\exp\big(-\frac{{\rm i}}{2}\langle\xi,\theta z\rangle-\frac{{\rm i}}{2}\langle\eta,\theta(z-\xi)\rangle\big)u(z-\xi-\eta)\\
=&\exp\big(-\frac{{\rm i}}{2}\langle\xi,\theta\eta\rangle\big)(U_\theta(\xi+\eta)u)(z).
\end{align*}
Taking into account that $\langle\xi,\theta\xi\rangle=0$, we deduce by setting $\eta=-\xi$ that the adjoint of $U_\theta(\xi)$ is $U_\theta(-\xi)$. We have thus obtained the Weyl relations
\begin{equation}\label{eq:weyl-relations}
U_\theta(\xi)U_\theta(\eta)=e^{-\frac{{\rm i}}{2}\langle\xi,\theta\eta\rangle}U_\theta(\xi+\eta)
\quad\text{and}\quad U_\theta(\xi)^*=U_\theta(-\xi).
\end{equation}
The quantum Euclidean space is described by the von Neumann algebra
$$
L_\infty(\mathbb R^n_\theta):=\{U_\theta(\xi):\xi\in\mathbb R^n\}''.
$$
We allow $\theta$ to have arbitrary rank.

We use the same notation for the integrated representation. For $f\in L_1(\mathbb R^n)$ we define $U_\theta(f)$ on $L_2(\mathbb R^n)$ by
$$
U_\theta(f)u:=\int_{\mathbb R^n}f(\xi)U_\theta(\xi)u d\xi.
$$
The integral is a Bochner integral for each vector in the representation space. By \cite[Lemma 2.3]{MSX2020} the resulting operator belongs to $L_\infty(\mathbb R^n_\theta)$ and satisfies
$$
\|U_\theta(f)\|_\infty\leq\|f\|_{L_1(\mathbb R^n)}.
$$
We choose the faithful normal semifinite trace $\tau_\theta$ on this algebra with the normalization of \cite[Definition 2.6 and Lemma 2.7]{MSX2020}, namely
\begin{equation}\label{eq:trace-normalization}
\tau_\theta(U_\theta(f))=(2\pi)^n f(0),\quad\forall f\in\mathcal S(\mathbb R^n).
\end{equation}
Recall that for $1\leq p<\infty$, $L_p(\mathbb R^n_\theta)$ denotes the $L_p$ space associated with the above trace. For an element of this space we write
$$
|x|:=(x^*x)^{1/2}\quad\text{and}\quad \|x\|_p:=\tau_\theta(|x|^p)^{1/p}.
$$
To explain the constant in the preceding trace formula, let us recall our convention for the Fourier transform. For a Schwartz function we have
$$
\widehat f(w):=\mathcal Ff(w)=\int_{\mathbb R^n}f(\xi)e^{-{\rm i}\langle\xi,w\rangle}d\xi
$$
and
$$
f(\xi)=(2\pi)^{-n}\int_{\mathbb R^n}\widehat f(w)e^{{\rm i}\langle\xi,w\rangle}dw.
$$
If $\theta=0$, the integrated representation is just convolution by $f$. Hence $U_0(f)$ is unitarily equivalent to the multiplication operator with symbol $\widehat f$. Evaluating the inversion formula at the origin, we obtain
$$
\tau_0(U_0(f))=(2\pi)^n f(0)=\int_{\mathbb R^n}\widehat f(w)dw,\quad\forall f\in\mathcal S(\mathbb R^n).
$$
Consequently, when we identify $L_\infty(\mathbb R^n_0)$ with $L_\infty(\mathbb R^n)$ by the Fourier transform, the canonical trace is integration with respect to Lebesgue measure.

We shall use the density of the quantum Schwartz algebra $\mathcal S(\mathbb R^n_\theta):=U_\theta(\mathcal S(\mathbb R^n))$ both in the weak-$*$ topology of $L_\infty(\mathbb R^n_\theta)$ and in the norm of $L_p(\mathbb R^n_\theta)$ for $1\leq p<\infty$. See \cite[Section 3.2 and Proposition 3.14 with $m=0$]{MSX2020}. For the trace given by \eqref{eq:trace-normalization}, the Plancherel formula \cite[Proposition 2.8]{MSX2020} reads, in its polarized form,
$$
\tau_\theta(U_\theta(g)^*U_\theta(f))=(2\pi)^n\int_{\mathbb R^n}\overline{g(\xi)}f(\xi)d\xi,\quad\forall f,g\in\mathcal S(\mathbb R^n).
$$
In particular, $(2\pi)^{-n/2}U_\theta$ is isometric on the Schwartz class and hence extends by density to an isometry from $L_2(\mathbb R^n)$ into $L_2(\mathbb R^n_\theta)$. The range of this extension is closed and contains the quantum Schwartz algebra. Thus the range is dense as well, and the extension is unitary.

We shall also need the inverse transform on the quantum Schwartz algebra in our estimates for the Poisson semigroup. For $x=U_\theta(f)$, $f\in\mathcal S(\mathbb R^n)$, we use \eqref{eq:weyl-relations} and the change of variables $\eta=\zeta+\xi$ to get
\begin{align*}
xU_\theta(\xi)^*
=&\int_{\mathbb R^n}f(\eta)U_\theta(\eta)U_\theta(-\xi)d\eta\\
=&\int_{\mathbb R^n}f(\eta)e^{\frac{{\rm i}}{2}\langle\eta,\theta\xi\rangle}U_\theta(\eta-\xi)d\eta\\
=&\int_{\mathbb R^n}f(\zeta+\xi)e^{\frac{{\rm i}}{2}\langle\zeta,\theta\xi\rangle}U_\theta(\zeta)d\zeta\\
=&U_\theta(g_\xi),
\end{align*}
where $g_\xi(\zeta):=f(\zeta+\xi)e^{\frac{{\rm i}}{2}\langle\zeta,\theta\xi\rangle}$. As $g_\xi\in\mathcal S(\mathbb R^n)$, we can apply the trace formula to the last expression. This gives
$$
(2\pi)^{-n}\tau_\theta(xU_\theta(\xi)^*)=(2\pi)^{-n}\tau_\theta(U_\theta(g_\xi))=g_\xi(0)=f(\xi).
$$
This calculation recovers the Weyl coefficients of $x$ from the trace. More precisely, we have
\begin{equation}\label{eq:weyl-coefficient}
\widehat x(\xi):=(2\pi)^{-n}\tau_\theta(xU_\theta(\xi)^*)\quad\text{and}\quad\widehat{U_\theta(f)}=f.
\end{equation}

\subsection{Translations and their generators}

Our choice of sign corresponds to $T_{-y}$ in \cite[Definition 3.5]{MSX2020}. For $y\in\mathbb R^n$ consider the unitary $V_y$ on $L_2(\mathbb R^n)$ defined by
$$
(V_yu)(z):=e^{-{\rm i}\langle y,z\rangle}u(z).
$$
Conjugation by these unitaries restricts to an action on the quantum Euclidean space. Indeed, $\sigma_y:=\operatorname{Ad}V_y$ is a normal $*$-automorphism of $L_\infty(\mathbb R^n_\theta)$, and the action $(\sigma_y)_{y\in\mathbb R^n}$ on the generators is given by the calculation
\begin{align*}
(V_yU_\theta(\xi)V_y^*u)(z)
=&e^{-{\rm i}\langle y,z\rangle}\exp\big(-\frac{{\rm i}}{2}\langle\xi,\theta z\rangle\big)e^{{\rm i}\langle y,z-\xi\rangle}u(z-\xi)\\
=&e^{-{\rm i}\langle y,\xi\rangle}(U_\theta(\xi)u)(z).
\end{align*}
This calculation and integration against $f$ give, respectively,
\begin{equation}\label{eq:translation-formula}
\sigma_y(U_\theta(\xi))=e^{-{\rm i}\langle y,\xi\rangle}U_\theta(\xi)
\quad\text{and}\quad\sigma_y(U_\theta(f))=U_\theta(e^{-{\rm i}\langle y,\cdot\rangle}f).
\end{equation}
It follows from \cite[Definition 3.5 and Theorem 3.6]{MSX2020} that the translations form a strongly continuous group of isometries on $L_p(\mathbb R^n_\theta)$ for $1\leq p<\infty$. We verify trace invariance first for positive $x\in L_1(\mathbb R^n_\theta)$. In this case positivity and the isometry on $L_1(\mathbb R^n_\theta)$ imply
$$
\tau_\theta(\sigma_y(x))=\|\sigma_y(x)\|_1=\|x\|_1=\tau_\theta(x).
$$
By linearity the trace is invariant on $L_1(\mathbb R^n_\theta)$. Now let $x\in L_\infty(\mathbb R^n_\theta)_+$ have infinite trace. Applying the inverse translation $\sigma_{-y}$ shows that $\sigma_y(x)$ must also have infinite trace. Indeed, finite trace of the translate would imply $x=\sigma_{-y}(\sigma_y(x))\in L_1(\mathbb R^n_\theta)$. This proves
\begin{equation}\label{eq:trace-invariance}
\tau_\theta(\sigma_y(x))=\tau_\theta(x),\quad\forall x\in L_\infty(\mathbb R^n_\theta)_+.
\end{equation}
This calculation applies to every antisymmetric $\theta$.

We shall estimate differences of translates by integrating a derivative along a line. For this purpose let us recall the derivatives on the quantum Schwartz algebra. As in \cite[Section 3.1, (3.1)]{MSX2020}, let $\mathcal D_j$ be multiplication by $z_j$ on $L_2(\mathbb R^n)$ with maximal domain $\{u\in L_2(\mathbb R^n):z_j u\in L_2(\mathbb R^n)\}$. The commutator $[\mathcal D_j,U_\theta(f)]$ on this domain has a bounded extension $\partial_j U_\theta(f)$ given by
$$
\partial_j U_\theta(f)=U_\theta(\xi_j f(\xi)),\quad\forall f\in\mathcal S(\mathbb R^n),\quad 1\leq j\leq n.
$$
Let $y=(y_1,\ldots,y_n)\in\mathbb R^n$ and $x=U_\theta(f)$ with $f\in\mathcal S(\mathbb R^n)$. The map $t\mapsto e^{-{\rm i}t\langle y,\cdot\rangle}f$ is differentiable on $\mathbb R$ in the Schwartz topology. The topology on $\mathcal S(\mathbb R^n_\theta)$ induced by $U_\theta$ is finer than the $L_p$ topology for each finite exponent, by \cite[Section 2.2.3]{MSX2020}. Hence we can differentiate \eqref{eq:translation-formula} in $L_p(\mathbb R^n_\theta)$ to obtain
\begin{align*}
\frac{d}{dt}\sigma_{ty}(U_\theta(f))
=&U_\theta\Big(\frac{d}{dt}(e^{-{\rm i}t\langle y,\cdot\rangle}f)\Big)\\
=&-{\rm i}\sum_{j=1}^n y_j U_\theta(\xi_j e^{-{\rm i}t\langle y,\xi\rangle} f(\xi))\\
=&-{\rm i}\sum_{j=1}^n y_j\sigma_{ty}(\partial_j U_\theta(f)).
\end{align*}
In terms of the derivatives introduced above, the identity reads
\begin{equation}\label{eq:generator}
\frac{d}{dt}\sigma_{ty}(x)=-{\rm i}\sum_{j=1}^ny_j\sigma_{ty}(\partial_jx),\quad\forall x\in\mathcal S(\mathbb R^n_\theta),\quad 1\leq p<\infty.
\end{equation}

\subsection{Scalar convolution kernels}

Let $k\in L_1(\mathbb R^n)$, $1\leq p<\infty$ and $x\in L_p(\mathbb R^n_\theta)$. In the notation of \cite[Definition 3.9]{MSX2020}, convolution with a scalar kernel is given by
$$
k^\sigma x:=\int_{\mathbb R^n}k(y)\sigma_y(x)dy.
$$
The integrand is strongly measurable by continuity of the action. The isometry of each translation implies Bochner integrability and gives Young's inequality in the form \cite[(3.10)]{MSX2020}
\begin{equation}\label{eq:young}
\|k^\sigma x\|_{L_p(\mathbb R^n_\theta)}\leq\|k\|_{L_1(\mathbb R^n)}\|x\|_{L_p(\mathbb R^n_\theta)}.
\end{equation}
With the convention $T_{-y}=\sigma_y$, the multiplier formula in \cite[(3.11)]{MSX2020} takes the form
\begin{equation}\label{eq:convolution-multiplier}
k^\sigma(U_\theta(f))=U_\theta((\mathcal Fk)f),\quad\forall f\in L_2(\mathbb R^n).
\end{equation}
There are two points to check if we want to use this multiplier identity for $f\in\mathcal S(\mathbb R^n)$ in $L_p(\mathbb R^n_\theta)$ with $1\leq p<\infty$. We first consider the left hand side. For $x:=U_\theta(f)$ the convolution integral converges in $L_p\cap L_2$ equipped with the sum norm. Indeed,
\begin{align*}
\int_{\mathbb R^n}\|k(y)\sigma_y(x)\|_{L_p\cap L_2}dy
=&\int_{\mathbb R^n}|k(y)|\big(\|\sigma_y(x)\|_p+\|\sigma_y(x)\|_2\big)dy\\
=&\|k\|_{L_1(\mathbb R^n)}(\|x\|_p+\|x\|_2)<\infty.
\end{align*}
Applying the two continuous inclusions to this integral, we see that the convolutions taken in $L_p$ and in $L_2$ agree. For the right hand side, observe that
$$
\|\widehat k f\|_{L_r(\mathbb R^n)}\leq\|\widehat k\|_{L_\infty(\mathbb R^n)}\|f\|_{L_r(\mathbb R^n)}
\leq\|k\|_{L_1(\mathbb R^n)}\|f\|_{L_r(\mathbb R^n)},\quad\forall r\in\{1,2\}.
$$
In particular the right-hand side of \eqref{eq:convolution-multiplier} can also be evaluated by the Weyl integral. Indeed, the two definitions of the Weyl map on $L_1$ and $L_2$ agree on their intersection by \cite[Proposition 2.8]{MSX2020}.

In Section \ref{sec:scalar-estimates} we shall have to compose one convolution operator with the adjoint of another. We give the calculation using only the action. Let $k,l\in L_1(\mathbb R^n)$. To justify the interchange of the two integrals, observe that
\begin{align*}
\int_{\mathbb R^n}\int_{\mathbb R^n}\|k(y)l(z)\sigma_{y+z}(x)\|_p dzdy
=&\int_{\mathbb R^n}|k(y)|dy\int_{\mathbb R^n}|l(z)|dz\|x\|_p\\
=&\|k\|_{L_1(\mathbb R^n)}\|l\|_{L_1(\mathbb R^n)}\|x\|_p.
\end{align*}
Using the group law, we may therefore apply Fubini's theorem and change variables to obtain
\begin{align*}
k^\sigma l^\sigma x
=&\int_{\mathbb R^n}k(y)\sigma_y\Big(\int_{\mathbb R^n}l(z)\sigma_z(x)dz\Big)dy\\
=&\int_{\mathbb R^n}\int_{\mathbb R^n}k(y)l(z)\sigma_{y+z}(x)dzdy\\
=&\int_{\mathbb R^n}\int_{\mathbb R^n}k(y)l(w-y)\sigma_w(x)dydw\\
=&\int_{\mathbb R^n}(k*l)(w)\sigma_w(x)dw.
\end{align*}
For the adjoint we write $\widetilde k(y):=\overline{k(-y)}$ and take the inner product $\langle x,v\rangle_{L_2}:=\tau_\theta(v^*x)$ on $L_2(\mathbb R^n_\theta)$. Since the translations are isometries, H\"older's inequality gives $|\tau_\theta(v^*\sigma_y(x))|\leq\|v\|_2\|x\|_2$. In particular the scalar integral below is absolutely convergent. By the invariance of the trace and a change of sign in the variable of integration we obtain
\begin{align*}
\langle k^\sigma x,v\rangle_{L_2}
=&\int_{\mathbb R^n}k(y)\tau_\theta(v^*\sigma_y(x))dy\\
=&\int_{\mathbb R^n}k(y)\tau_\theta(\sigma_{-y}(v)^*x)dy\\
=&\Big\langle x,\int_{\mathbb R^n}\overline{k(y)}\sigma_{-y}(v)dy\Big\rangle_{L_2}\\
=&\langle x,(\widetilde k)^\sigma v\rangle_{L_2}.
\end{align*}
We have proved the identities
\begin{equation}\label{eq:composition-adjoint}
k^\sigma l^\sigma=(k*l)^\sigma\quad\text{and}\quad (k^\sigma)^*=(\widetilde k)^\sigma\quad\text{on }L_2.
\end{equation}
In particular, $k^\sigma(l^\sigma)^*=(k*\widetilde l)^\sigma$. This identity expresses the product in terms of the correlation of two scalar kernels. Its proof applies to all the trace-preserving actions considered in Section \ref{sec:positive-estimates}.

\bigskip
\section{Positive estimates and the unmodulated singular integral}\label{sec:positive-estimates}

The estimates for positive averages used in Section \ref{sec:scalar-estimates} hold for arbitrary trace-preserving actions. We work in this generality in order to treat at the same time translations on quantum Euclidean spaces and translations of operator-valued functions. We shall pass from the latter to the former by transference when treating the unmodulated singular integral. We also give the dual formulation needed for sums of adjoints.

Let $(\mathcal M,\tau)$ be a von Neumann algebra with a normal semifinite faithful trace and let $(\sigma_y)_{y\in\mathbb R^n}$ be an action on this algebra by normal trace-preserving $*$-automorphisms. Throughout this section we assume that for each $1\leq p<\infty$,
$$
\lim_{y\to0}\|\sigma_y(x)-x\|_{L_p(\mathcal M)}=0,\quad\forall x\in L_p(\mathcal M).
$$
As before, $L_p(\mathcal M)=L_p(\mathcal M,\tau)$. Besides the action considered in Section \ref{sec:quantum-setup}, we shall frequently use the algebra $\mathcal A:=L_\infty(\mathbb R^n)\overline\otimes\mathcal N$ with the product trace, where $\mathcal N$ is a semifinite von Neumann algebra. Recall the following isometry (see \cite[Section 2.1]{HLW2025})
\begin{equation}\label{eq:spatial-lp}
L_p(\mathcal A)=L_p(\mathbb R^n;L_p(\mathcal N)),\quad 1\leq p<\infty.
\end{equation}
On this space $\sigma_y F(u)=F(u-y)$. The continuity of translations on scalar functions implies continuity on each elementary tensor. It follows on finite sums by linearity and hence, by density and isometry, on the whole space.

If $h\in L_1(\mathbb R^n)$, the Bochner integral $h^\sigma x:=\int_{\mathbb R^n}h(y)\sigma_y(x)dy$ defines a bounded operator on $L_p(\mathcal M)$. Both \eqref{eq:young} and \eqref{eq:composition-adjoint} follow as in the preceding section. On the algebra itself we use duality. Namely, given $x\in\mathcal M$ we require that for all $v\in L_1(\mathcal M)$ the pairing with $h^\sigma x$ be given by
$$
\tau(v^*h^\sigma x):=\int_{\mathbb R^n}h(y)\tau(\sigma_{-y}(v)^*x)dy.
$$
By the strong continuity of the action on $L_1(\mathcal M)$, the scalar function under the integral sign is measurable. Moreover,
\begin{align*}
\Big|\int_{\mathbb R^n}h(y)\tau(\sigma_{-y}(v)^*x)dy\Big|
\leq&\int_{\mathbb R^n}|h(y)|\|\sigma_{-y}(v)\|_1\|x\|_{\mathcal M}dy\\
=&\|h\|_{L_1(\mathbb R^n)}\|v\|_1\|x\|_{\mathcal M}.
\end{align*}
This proves existence and uniqueness by duality. Setting $\widetilde h(y)=\overline{h(-y)}$, we get, by a change of variables,
$$
\tau(v^*h^\sigma x)=\tau((\widetilde h^\sigma v)^*x).
$$
This also shows that $h^\sigma:\mathcal M\to\mathcal M$ is normal. Its operator norm is less than or equal to $\|h\|_{L_1(\mathbb R^n)}$.

On $\mathcal M\cap L_p(\mathcal M)$ both integrals coincide. Indeed the weak-$*$ integral and the Bochner integral agree when tested against any $v\in L_1(\mathcal M)\cap L_{p'}(\mathcal M)$, $1/p+1/p'=1$, by the trace property and invariance under translations. To see that this suffices, consider an element of $\mathcal M+L_p(\mathcal M)$ with polar decomposition $z=u|z|\ne0$. We can find by semifiniteness a nonzero projection $f\leq\mathds{1}_{(\delta,\infty)}(|z|)$ of finite trace for some $\delta>0$. Then $uf\in L_1(\mathcal M)\cap L_{p'}(\mathcal M)$ and
$$
\tau((uf)^*z)=\tau(f|z|)=\tau(f|z|f)\geq\delta\tau(f)>0.
$$

We use two descriptions of the maximal norm, both recalled in \cite[Section 2, Proposition 2.1 and Remark 2.4]{JX2007}. In either description it suffices to work with finite subfamilies, since the supremum of their norms is the norm of the whole family. For positive averages our task is to find one positive element dominating every average in the family. Indeed, for $(x_i)_i\subset L_p(\mathcal M)_+$ we have
\begin{equation}\label{eq:positive-majorant}
\|(x_i)_i\|_{L_p(\mathcal M;\ell_\infty)}=\inf\{\|z\|_{L_p(\mathcal M)}:z\geq x_i\geq0\text{ for all }i\}.
\end{equation}
Suppose now that the $y_i$ are selfadjoint and that $-z\leq y_i\leq z$ for all indices, with $z\in L_p(\mathcal M)_+$. By \cite[Section 2]{JX2007} applied to the positive elements $(z+y_i)/2$ we may write $y_i=z^{1/2}v_i z^{1/2}$ with selfadjoint contractions $v_i\in\mathcal M$. Consequently,
\begin{equation}\label{eq:order-factorization}
\|(y_i)_i\|_{L_p(\mathcal M;\ell_\infty)}\leq\|z\|_{L_p(\mathcal M)}.
\end{equation}
Let $1<p,q<\infty$ be conjugate exponents. By duality, for a finite family we have
$$
\|(x_i)_i\|_{L_p(\mathcal M;\ell_\infty)}=\sup_{\|(z_i)_i\|_{L_q(\mathcal M;\ell_1)}\leq1}\Big|\sum_i\tau(z_i^*x_i)\Big|,
$$
where
\begin{equation}\label{eq:dualnorm}
\|(z_i)_i\|_{L_q(\mathcal M;\ell_1)}=\inf_{z_i=\sum_k u_{ki}^*v_{ki}}\Big\|\sum_{i,k}u_{ki}^*u_{ki}\Big\|_q^{1/2}\Big\|\sum_{i,k}v_{ki}^*v_{ki}\Big\|_q^{1/2}.
\end{equation}
Here the infimum is taken over factorizations with $u_{ki},v_{ki}$ in $L_{2q}(\mathcal M)$ for which both sums of squares converge in $L_q(\mathcal M)$.

For $t>0$, let the Poisson kernel be given by
$$
\mathsf P_t(y):=c_n\frac{t}{(t^2+|y|^2)^{(n+1)/2}}\quad\text{and}\quad c_n:=\frac{\Gamma((n+1)/2)}{\pi^{(n+1)/2}}.
$$
We write $\mathsf P_t^\sigma:=(\mathsf P_t)^\sigma$. The maximal inequality for subordinate semigroups in \cite[Corollary 4.6]{JX2007} gives the following estimate.

\begin{lemma}\label{lem:poisson-maximal}
Let $1<p<\infty$. Then for any $G\in L_p(\mathcal M)_+$ we have
$$
\|(\mathsf P_t^\sigma G)_{t>0}\|_{L_p(\mathcal M;\ell_\infty)}\lesssim_p\|G\|_{L_p(\mathcal M)}.
$$
The implicit constant depends only on the exponent and is independent of the action, the algebra and $n$.
\end{lemma}

\begin{proof}
We apply the maximal theorem of Junge and Xu \cite[Corollary 4.6]{JX2007} to the semigroup subordinated to the heat semigroup. To verify that the latter satisfies the required assumptions, let
$$
g_s(y):=(4\pi s)^{-n/2}\exp\big(-\frac{|y|^2}{4s}\big),\quad T_s:=g_s^\sigma,\quad\text{and}\quad T_0:=\operatorname{id}.
$$
By \eqref{eq:composition-adjoint} and the Gaussian convolution formula we get $T_sT_r=(g_s*g_r)^\sigma=T_{s+r}$. Also, $g_s$ being a probability density, $T_s$ is a positive unital contraction. By the invariance of the trace we have for $x\in L_1(\mathcal M)_+$
$$
\tau(T_s x)=\int_{\mathbb R^n}g_s(y)\tau(\sigma_y x)dy=\tau(x).
$$
By semifiniteness, every element in $\mathcal M_+$ is the supremum of an increasing net of positive elements of finite trace. Hence the preceding identity extends to all positive elements by the normality of $T_s$ and $\tau$. For $x\in\mathcal M$ and $v\in L_1(\mathcal M)$, using the evenness of $g_s$, we get
\begin{align*}
\tau((T_sx)v)
=&\int_{\mathbb R^n}g_s(y)\tau((\sigma_y x)v)dy\\
=&\int_{\mathbb R^n}g_s(y)\tau(x\sigma_{-y}v)dy\\
=&\tau(xT_sv).
\end{align*}
Let us check the continuity of the semigroup on $L_p(\mathcal M)$ for $1\leq p<\infty$. Since the Gaussian has integral one,
\begin{align*}
\|T_sx-x\|_p
\leq&\int_{\mathbb R^n}g_s(y)\|\sigma_y(x)-x\|_pdy\\
=&\int_{\mathbb R^n}g_1(w)\|\sigma_{\sqrt{s}w}(x)-x\|_pdw\to0\quad(s\downarrow0),
\end{align*}
where the last assertion follows from the dominated convergence theorem. Indeed, for every fixed point of the integration domain, the integrand tends to zero by hypothesis and is majorized by $2g_1(w)\|x\|_p$. To compare two positive times, we factor out the contraction at the smaller time and apply the preceding estimate to the difference of the times. By the trace identity above, strong continuity on the predual implies weak-$*$ continuity on $\mathcal M$.

We now subordinate the heat semigroup. Writing $a:=1+|y|^2/t^2$, we obtain by direct calculation
\begin{align*}
\frac{1}{\sqrt\pi}\int_0^\infty e^{-u}u^{-1/2}g_{t^2/(4u)}(y)du
=&\pi^{-(n+1)/2}t^{-n}\int_0^\infty u^{(n-1)/2}e^{-au}du\\
=&\pi^{-(n+1)/2}t^{-n}a^{-(n+1)/2}\Gamma((n+1)/2)\\
=&c_n\frac{t}{(t^2+|y|^2)^{(n+1)/2}}=\mathsf P_t(y).
\end{align*}
As $\pi^{-1/2}e^{-u}u^{-1/2}$ is a probability density on the positive half-line and $\|g_s\|_{L_1(\mathbb R^n)}=1$, the isometry of translations allows us to apply Fubini's theorem. Thus
$$
\mathsf P_t^\sigma G=\frac{1}{\sqrt\pi}\int_0^\infty e^{-u}u^{-1/2}T_{t^2/(4u)}G du.
$$
By the subordination formula \cite[(4.2)]{JX2007}, we may therefore apply Corollary 4.6 of the same paper with exponent $1/2$. The resulting constant depends only on $p$.
\end{proof}

We shall apply this estimate to families of complex kernels. Each kernel may be dominated by a Poisson kernel at a different scale.

\begin{lemma}\label{lem:complex-domination}
Let $(h_i)_i\subset L_1(\mathbb R^n)$. Assume that $B\geq0$ and that for each $i$ there exists $t_i>0$ such that $|h_i|\leq B\mathsf P_{t_i}$. Then for $1<p<\infty$ and $x\in L_p(\mathcal M)$ we have
$$
\|(h_i^\sigma x)_i\|_{L_p(\mathcal M;\ell_\infty)}\lesssim_p B\|x\|_{L_p(\mathcal M)}.
$$
\end{lemma}

\begin{proof}
If $x\geq0$, it follows from the hypothesis and the positivity of $\sigma_y(x)$ that
$$
-B\mathsf P_{t_i}^\sigma x\leq\operatorname{Re}(h_i^\sigma x)\leq B\mathsf P_{t_i}^\sigma x
$$
and
$$
-B\mathsf P_{t_i}^\sigma x\leq\operatorname{Im}(h_i^\sigma x)\leq B\mathsf P_{t_i}^\sigma x.
$$
By Lemma \ref{lem:poisson-maximal} and \eqref{eq:positive-majorant}, for $\delta>0$ choose $z\in L_p(\mathcal M)_+$ with
$$
B\mathsf P_{t_i}^\sigma x\leq z,\quad\forall i,
$$
and $\|z\|_p\leq C_pB\|x\|_p+\delta$. By \eqref{eq:order-factorization},
\begin{align*}
\|(h_i^\sigma x)_i\|_{L_p(\mathcal M;\ell_\infty)}
\leq&\|(\operatorname{Re}(h_i^\sigma x))_i\|_{L_p(\mathcal M;\ell_\infty)}\\
&+\|(\operatorname{Im}(h_i^\sigma x))_i\|_{L_p(\mathcal M;\ell_\infty)}\\
\leq&2\|z\|_p\leq2C_pB\|x\|_p+2\delta.
\end{align*}
Letting $\delta\to0$ proves the assertion for positive elements.

For arbitrary $x$, set $x_1=(\operatorname{Re}x)_+$, $x_2=(\operatorname{Re}x)_-$, $x_3=(\operatorname{Im}x)_+$ and $x_4=(\operatorname{Im}x)_-$. Since $x=x_1-x_2+{\rm i}x_3-{\rm i}x_4$ and $\|x_j\|_p\leq\|x\|_p$ for $1\leq j\leq4$, the positive case and the triangle inequality yield
\begin{align*}
\|(h_i^\sigma x)_i\|_{L_p(\mathcal M;\ell_\infty)}
\leq&\sum_{j=1}^4\|(h_i^\sigma x_j)_i\|_{L_p(\mathcal M;\ell_\infty)}\\
\leq&2C_p B\sum_{j=1}^4\|x_j\|_p\leq8C_p B\|x\|_p.
\end{align*}
\end{proof}

The adjoint estimate in Section \ref{sec:scalar-estimates} will involve the norm of the sum of the positive test elements. We must therefore decompose an arbitrary test family in such a way that we retain control of the sums. We use the polarization argument in \cite[Proposition 2.1(i)]{JX2007}. At $p=2$ the following form will suffice.

\begin{lemma}\label{lem:positive-testing}
Let $(A_i)_i$ be a finite family of bounded complex-linear operators on $L_2(\mathcal M)$ and denote their Hilbert space adjoints by $A_i^*$. Assume that
$$
\Big\|\sum_i A_i^*g_i\Big\|_{L_2(\mathcal M)}\leq D\Big\|\sum_i g_i\Big\|_{L_2(\mathcal M)},\quad\forall g_i\in L_2(\mathcal M)_+.
$$
Then for every $x\in L_2(\mathcal M)$ we have
$$
\|(A_ix)_i\|_{L_2(\mathcal M;\ell_\infty)}\leq4D\|x\|_{L_2(\mathcal M)}.
$$
\end{lemma}

\begin{proof}
We construct four positive families from a single factorization $z_i=\sum_k u_{ki}^*v_{ki}$ as in \eqref{eq:dualnorm}, with $q=2$. The two sums of squares that enter the factorization formula are
$$
U:=\sum_{i,k}u_{ki}^*u_{ki}\quad\text{and}\quad V:=\sum_{i,k}v_{ki}^*v_{ki}.
$$
If $U=0$ or $V=0$, then $(z_i)_i=0$ and there is nothing to prove. In the other case, multiplying $u_{ki}$ by $s:=(\|V\|_2/\|U\|_2)^{1/4}$ and $v_{ki}$ by $s^{-1}$ does not change $z_i$. Moreover,
$$
\|s^2U\|_2=s^2\|U\|_2=\|U\|_2^{1/2}\|V\|_2^{1/2}=s^{-2}\|V\|_2=\|s^{-2}V\|_2.
$$
We can therefore assume that $\|U\|_2=\|V\|_2$. For $l\in\{0,1,2,3\}$, let
$$
g_i^{(l)}:=\frac14\sum_k(u_{ki}+{\rm i}^l v_{ki})^*(u_{ki}+{\rm i}^l v_{ki}).
$$
By $(a+b)^*(a+b)\leq2(a^*a+b^*b)$, every finite tail is dominated by half the sum of the corresponding tails of the two series of squares. This gives convergence in $L_2(\mathcal M)$ and
$$
0\leq\sum_i g_i^{(l)}\leq\frac{U+V}{2}.
$$
On the other hand, as $\sum_{l=0}^3{\rm i}^{-l}=\sum_{l=0}^3{\rm i}^{-2l}=0$, we have by polarization
\begin{align*}
\sum_{l=0}^3{\rm i}^{-l}g_i^{(l)}
=&\frac14\sum_{l=0}^3\sum_k{\rm i}^{-l}\big(u_{ki}^*u_{ki}+{\rm i}^lu_{ki}^*v_{ki}\\
&+{\rm i}^{-l}v_{ki}^*u_{ki}+v_{ki}^*v_{ki}\big)\\
=&\sum_k u_{ki}^*v_{ki}=z_i.
\end{align*}
By the triangle inequality, the hypothesis of the lemma and the monotonicity of the $L_2$ norm on positive elements, we get
\begin{align*}
\Big\|\sum_i A_i^*z_i\Big\|_2
\leq&\sum_{l=0}^3\Big\|\sum_i A_i^*g_i^{(l)}\Big\|_2\\
\leq&D\sum_{l=0}^3\Big\|\sum_i g_i^{(l)}\Big\|_2\\
\leq&2D\|U+V\|_2\\
\leq&4D\|U\|_2^{1/2}\|V\|_2^{1/2}.
\end{align*}
Taking the infimum over all factorizations in \eqref{eq:dualnorm} and applying the duality formula, we get
\begin{align*}
\|(A_ix)_i\|_{L_2(\mathcal M;\ell_\infty)}
=&\sup_{\|(z_i)_i\|_{L_2(\mathcal M;\ell_1)}\leq1}\Big|\tau\Big(\Big(\sum_i A_i^*z_i\Big)^*x\Big)\Big|\\
\leq&\sup_{\|(z_i)_i\|_{L_2(\mathcal M;\ell_1)}\leq1}\Big\|\sum_i A_i^*z_i\Big\|_2\|x\|_2\\
\leq&4D\|x\|_2.
\end{align*}
\end{proof}

\subsection{A transference principle}\label{sec:transference-principle}

We shall use the strong-type part of Calder\'on's transference principle \cite[Theorem 1]{C1968} in the noncommutative setting. Hong \cite[Theorem 3.1 and Remark 3.5, arXiv version]{H2020} states the theorem for compactly supported probability measures and observes in Remark 3.5 that one can use compactly supported integrable kernels. We give the precise form needed here and explain how it follows from that result.

Let $(\mathcal N,\tau)$ be a semifinite von Neumann algebra. Suppose that $\alpha$ is an action of $\mathbb R^n$ by trace-preserving normal $*$-automorphisms, strongly continuous on $L_r(\mathcal N)$ for $1\leq r<\infty$. On $\mathcal A:=L_\infty(\mathbb R^n)\overline\otimes\mathcal N$ we take the product trace and use \eqref{eq:spatial-lp}.

\begin{theorem}\label{thm:action-transference}
Let $1<p<\infty$ and let $(k_i)_{i\in I}$ be a family of compactly supported functions in $L_1(\mathbb R^n)$. Suppose that for all $F\in L_p(\mathcal A)$,
\begin{equation}\label{eq:semicommutative-input}
\|(k_i*F)_{i\in I}\|_{L_p(\mathcal A;\ell_\infty)}\leq A_p\|F\|_{L_p(\mathcal A)}.
\end{equation}
Then for every $x\in L_p(\mathcal N)$,
\begin{equation}\label{eq:action-output}
\Big\|\Big(\int_{\mathbb R^n} k_i(y)\alpha_y(x)dy\Big)_{i\in I}\Big\|_{L_p(\mathcal N;\ell_\infty)}
\leq A_p\|x\|_{L_p(\mathcal N)}.
\end{equation}
\end{theorem}

\begin{proof}
We apply \cite[Theorem 3.1 and Remark 3.5, arXiv version]{H2020}. The weak-$*$ continuity of the action on $\mathcal N$ follows from strong continuity on its predual $L_1(\mathcal N)$. Note that in the proof of (3.1) in that paper the convolution inequality is used only for the algebra $\mathcal N$ under consideration.

It suffices to prove the assertion for a finite set of indices $I_0$. Choose $B_S:=\{y\in\mathbb R^n:|y|<S\}$ containing the supports of the corresponding kernels. Assign to these kernels consecutive parameter values $t\geq S+1$, starting one unit beyond the radius of this ball. Set the kernel equal to zero up to the radius of the ball and again one unit after the last assigned value. Linear interpolation on the intervening intervals preserves the condition $\operatorname{supp}k_t\subset\overline B_t$ and gives continuity in $t$ in the integral norm. For any factorization $k_i*F=bz_ic$ (with zero middle factor for the zero kernel) we have
$$
((1-\lambda)k_i+\lambda k_j)*F=b((1-\lambda)z_i+\lambda z_j)c,\quad\forall 0\leq\lambda\leq1.
$$
Since $\|(1-\lambda)z_i+\lambda z_j\|_\infty\leq\sup_i\|z_i\|_\infty$, the constant $A_p$ remains unchanged.

Put $JF(s):=F(-s)$. The isometry $J$ of $L_p$ induces an isometry of the maximal space by factorization. By definition,
\begin{align*}
J(k_i*(JF))(s)
=&\int_{\mathbb R^n}k_i(y)(JF)(-s-y)dy\\
=&\int_{\mathbb R^n}k_i(y)F(s+y)dy.
\end{align*}
Applying \eqref{eq:semicommutative-input} to the reflected function, we obtain
\begin{align*}
\Big\|\Big(\int_{\mathbb R^n}k_i(y)F(\cdot+y)dy\Big)_{i\in I_0}\Big\|_{L_p(\mathcal A;\ell_\infty)}
=&\|(k_i*(JF))_{i\in I_0}\|_{L_p(\mathcal A;\ell_\infty)}\\
\leq&A_p\|JF\|_{L_p(\mathcal A)}\\
=&A_p\|F\|_{L_p(\mathcal A)}.
\end{align*}
Observe that each integral in \eqref{eq:action-output} is well defined. Indeed, its integrand is strongly measurable by the continuity of the orbit and
$$
\int_{\mathbb R^n}|k_i(y)|\|\alpha_y(x)\|_{L_p(\mathcal N)}dy
=\|k_i\|_{L_1(\mathbb R^n)}\|x\|_{L_p(\mathcal N)}.
$$
We may now apply Hong's theorem to get \eqref{eq:action-output} for $I_0$ with the same constant $A_p$. The assertion follows from \cite[Proposition 2.1(ii) and Remark 2.4]{JX2007} by taking the supremum over the finite subsets of $I$. See also \cite[Theorem 3.1 and Remark 3.2]{HLW2021}.
\end{proof}

\subsection{The unmodulated singular integral}\label{sec:nonoscillatory}

We now turn to the kernel $K$ of \eqref{eq:kernel}. To decompose it into annuli, write $B_R:=\{y\in\mathbb R^n:|y|<R\}$ and $W:=\|\Omega\|_{C^1(\mathbb S^{n-1})}$. Choose a radial function $\rho\in C_c^\infty(\mathbb R^n)$ depending only on $n$ such that $0\leq\rho\leq1$, $\rho|_{B_1}=1$ and $\rho|_{\mathbb R^n\setminus B_2}=0$. For each $N>0$, define
$$
K_N(y):=\big(\rho(y/N)-\rho(2y/N)\big)K(y).
$$
Note that $\operatorname{supp}K_N\subset\{y:N/2\leq |y|\leq2N\}$. Since the cutoffs are radial, the cancellation on the sphere gives
$$
\int_{\mathbb R^n}K_N(y)dy=\int_{N/2}^{2N}\big(\rho(re_1/N)-\rho(2re_1/N)\big)\frac{dr}{r}\int_{\mathbb S^{n-1}}\Omega(v)dS(v)=0.
$$
Let $v=y/|y|$ and let $e_j$ denote the $j$th coordinate vector. Since $\partial_{y_j}|y|=v_j$ and $\partial_{y_j}v=|y|^{-1}(e_j-v_jv)$, differentiation gives
\begin{align*}
\partial_{y_j}K(y)
=&\partial_{y_j}(|y|^{-n}\Omega(v))\\
=&|y|^{-n-1}\big(\nabla_{\mathbb S}\Omega(v)\cdot(e_j-v_jv)-nv_j\Omega(v)\big),
\end{align*}
where $\nabla_{\mathbb S}$ denotes the spherical gradient. We thus have
\begin{equation}\label{eq:kernel-size}
|K(y)|+|y||\nabla K(y)|\lesssim_n W|y|^{-n},\quad\forall y\ne0.
\end{equation}
Set $\chi_N(y)=\rho(y/N)-\rho(2y/N)$ and $E_N:=\{y:N/2\leq|y|\leq2N\}$. Since $|\chi_N|\leq1$ and $|\nabla\chi_N|\lesssim_n N^{-1}$, it follows from \eqref{eq:kernel-size} and the product rule that
\begin{align*}
\|K_N\|_{L_1(\mathbb R^n)}+N\|\nabla K_N\|_{L_1(\mathbb R^n)}
\leq&\int_{E_N}\big(|\chi_NK|+N|\nabla\chi_N||K|+N|\chi_N||\nabla K|\big)(y)dy\\
\lesssim&_{n}W\int_{N/2}^{2N}(1+N/r)\frac{dr}{r}\lesssim_n W.
\end{align*}
For $|y|\leq2N$ we have $\mathsf P_N(y)\geq c_n5^{-(n+1)/2}N^{-n}$. On the support of $K_N$ we may therefore use \eqref{eq:kernel-size} to obtain
$$
|K_N(y)|\lesssim_n W\mathsf P_N(y),\quad\forall y\in\mathbb R^n.
$$

For integers $A\leq B$ we write $L_{A,B}:=\sum_{j=A}^BK_{2^j}$ and $L_{A,B}^\sigma:=(L_{A,B})^\sigma$.

The estimate of Hong, Lai and Xu \cite[Theorem 1.5(i)]{HLX2023} concerns sharp truncations. We first compare these with the smooth annular sums on the spatial algebra. Theorem \ref{thm:action-transference} then allows us to pass to the Weyl action.

\begin{lemma}\label{lem:unmodulated-maximal}
For $1<p<\infty$ we have, for all $x\in L_p(\mathbb R^n_\theta)$,
$$
\Big\|\Big(\sum_{j=A}^BK_{2^j}^\sigma x\Big)_{A\leq B}\Big\|_{L_p(\mathbb R^n_\theta;\ell_\infty)}\lesssim_{n,p}\|\Omega\|_{C^1(\mathbb S^{n-1})}\|x\|_{L_p(\mathbb R^n_\theta)}.
$$
The estimate is uniform in $\theta$. The assertion remains valid for the translation action on $L_\infty(\mathbb R^n)\overline\otimes\mathcal N$ with the product trace for any semifinite von Neumann algebra $\mathcal N$, with the same dependence of the constant.
\end{lemma}

\begin{proof}[Proof of Lemma \ref{lem:unmodulated-maximal} for separable representations]
Fix a semifinite algebra $\mathcal N$ represented faithfully and normally on a separable Hilbert space as in \cite[Section 2.1]{HLX2023}. By Hong, Lai and Xu \cite[Theorem 1.5(i)]{HLX2023}, applied separately to the real and imaginary parts of $\Omega$ (both in $L\log^+L(\mathbb S^{n-1})$ with mean zero), we have for compactly supported simple functions $F$
$$
\|(T_{\Omega,R}F)_{R>0}\|_{L_p(\mathcal A;\ell_\infty)}\leq C_{\Omega,n,p,\mathcal N}\|F\|_{L_p(\mathcal A)},
$$
where $T_{\Omega,R}F(u):=\int_{|y|>R}K(y)F(u-y)dy$. For $R>0$ let
$$
S_R(y):=(1-\rho(y/R))K(y)\quad\text{and}\quad H_R:=S_R-\mathds{1}_{(R,\infty)}(|\cdot|)K.
$$
Since $H_R=[\mathds{1}_{[0,R]}(|\cdot|)-\rho(\cdot/R)]K$ vanishes off the annulus between the two cutoff radii, we have almost everywhere
$$
|H_R(y)|\leq WR^{-n}\mathds{1}_{[R,2R]}(|y|)\lesssim_n W\mathsf P_R(y).
$$
By Lemma \ref{lem:complex-domination}, we obtain
$$
\|(H_R*F)_{R>0}\|_{L_p(\mathcal A;\ell_\infty)}\lesssim_{n,p}W\|F\|_{L_p(\mathcal A)}.
$$
Recall that
\begin{align*}
L_{A,B}
=&\sum_{j=A}^B\big(\rho(\cdot/2^j)-\rho(\cdot/2^{j-1})\big)K\\
=&\big(\rho(\cdot/2^B)-\rho(\cdot/2^{A-1})\big)K\\
=&S_{2^{A-1}}-S_{2^B}.
\end{align*}
It follows from $S_R*F=T_{\Omega,R}F+H_R*F$ and the preceding inequalities that
\begin{align*}
\|(L_{A,B}*F)_{A\leq B}\|_{L_p(\mathcal A;\ell_\infty)}
\leq&2\|(T_{\Omega,R}F)_{R>0}\|_{L_p(\mathcal A;\ell_\infty)}\\
&+2\|(H_R*F)_{R>0}\|_{L_p(\mathcal A;\ell_\infty)}\\
\lesssim&_{n,p}(C_{\Omega,n,p,\mathcal N}+W)\|F\|_{L_p(\mathcal A)}.
\end{align*}
By density the same inequality holds for any $F\in L_p(\mathcal A)$. Indeed, by \eqref{eq:young} we can pass to the limit for each finite set of pairs $A\leq B$ and then take the supremum.

To obtain the linear dependence on $W$ for a given algebra $\mathcal N$, let $X:=\{v\in C^1(\mathbb S^{n-1}):\int_{\mathbb S^{n-1}}v dS=0\}$. For a finite set $J$ of pairs of integers $A\leq B$ define
$$
\Phi_J(v)F:=(L_{A,B}[v]*F)_{(A,B)\in J},
$$
where $L_{A,B}[v]$ is the annular sum corresponding to $v$. Let $\|\Phi_J(v)\|$ denote the norm of this operator from $L_p(\mathcal A)$ to $L_p(\mathcal A;\ell_\infty(J))$. By \eqref{eq:young} and the estimates on the individual annuli, we have
\begin{align*}
\|\Phi_J(v)\|
\leq&\sum_{(A,B)\in J}\|L_{A,B}[v]\|_{L_1(\mathbb R^n)}\\
\leq&\sum_{(A,B)\in J}\sum_{j=A}^B\|K_{2^j}[v]\|_{L_1(\mathbb R^n)}\\
\lesssim&_{n}\|v\|_{C^1}\sum_{(A,B)\in J}(B-A+1).
\end{align*}
This bound grows with the lengths of the intervals. We use it only to conclude that each $\Phi_J$ is a bounded linear map on $X$. Moreover, $\sup_J\|\Phi_J(v)\|<\infty$ for each $v\in X$ by what we have just proved. Regarding the range spaces as subspaces of their $\ell_\infty$ sum and applying the uniform boundedness principle, we get
$$
C(\mathcal N):=\sup_J\|\Phi_J\|<\infty.
$$
Consequently,
\begin{align*}
\|(L_{A,B}*F)_{A\leq B}\|_{L_p(\mathcal A;\ell_\infty)}
=&\sup_J\|\Phi_J(\Omega)F\|_{L_p(\mathcal A;\ell_\infty(J))}\\
\leq&C(\mathcal N)W\|F\|_{L_p(\mathcal A)}.
\end{align*}

Suppose now that there exists a sequence of separably represented algebras $\mathcal N_k$ with $C(\mathcal N_k)>k$. Let $\mathcal N:=\bigoplus_k\mathcal N_k$ with the sum of the traces. Clearly this algebra still admits a faithful normal representation on a separable Hilbert space.

Let $I_k$ and $Q_k$ be the canonical injection and projection, respectively. By \eqref{eq:maximal-norm} their spatial extensions are contractions on the corresponding maximal spaces. With the coefficient algebras indicated as superscripts, we have for $\Phi_J^{\mathcal N}$ and $\Phi_J^{\mathcal N_k}$
$$
\Phi_J^{\mathcal N_k}(v)=Q_k\Phi_J^{\mathcal N}(v)I_k,
$$
and consequently
$$
k<C(\mathcal N_k)=\sup_J\|\Phi_J^{\mathcal N_k}\|\leq\sup_J\|\Phi_J^{\mathcal N}\|=C(\mathcal N).
$$
This contradicts the finiteness of the last term. We have therefore obtained a constant $C_{n,p}$ depending on $n,p$ alone.
\end{proof}

\begin{proof}[Proof of Lemma \ref{lem:unmodulated-maximal} for general spatial translations]
Let $\mathcal N$ be any semifinite von Neumann algebra. We shall need the following simple fact about $L_p(\mathcal A)$. Given a compactly supported simple function, we can approximate it by simple functions supported in the same compact set and with bounded values in corners of finite trace. Indeed, if $x=u|x|\in L_p(\mathcal N)$, for $M>1$ let $e_M=\mathds{1}_{[M^{-1},M]}(|x|)$ and $x_M=xe_M$. Then
$$
\|x-x_M\|_p^p=\tau(|x|^p\mathds{1}_{(0,M^{-1})\cup(M,\infty)}(|x|))\to0\quad(M\to\infty)
$$
and
$$
\tau(e_M)=\tau(e_M|x|^{-p}|x|^p)\leq M^p\|x\|_p^p,
$$
where $|x|^{-p}$ is defined on the range of $e_M$. Thus $x_M$ is bounded, with right support $e_M$ and left support $ue_Mu^*$ of finite trace. By \eqref{eq:spatial-lp}, if $E_j$ are disjoint measurable sets of finite measure and the sum is finite,
$$
\Big\|\sum_j\mathds{1}_{E_j}(x_j-x_{j,M})\Big\|_{L_p(\mathcal A)}^p=\sum_j|E_j|\|x_j-x_{j,M}\|_p^p\to0.
$$
It follows by density of compactly supported simple functions that we need only consider such functions with bounded values having support projections of finite trace. For such an $F$ with values $x_1,\ldots,x_m$, let $e$ be the join of all their left and right supports. Then $\tau(e)<\infty$ and $ex_je=x_j$ for all $j$. Denote by $\mathcal B$ the von Neumann subalgebra generated by these values and the identity of $e\mathcal N e$.

Left multiplication gives a faithful normal representation on $L_2(\mathcal B)$. To see that this Hilbert space is separable, note that the unital $C^*$-algebra generated by the finitely many values is norm separable. It is also $L_2$-dense by the Kaplansky density theorem and finiteness of the trace. Put $\mathcal A_{\mathcal B}=L_\infty(\mathbb R^n)\overline\otimes\mathcal B$. The trace-preserving inclusion of $\mathcal A_{\mathcal B}$ into $\mathcal A$ induces an isometry on $L_p$. By \eqref{eq:maximal-norm} and the preceding case we get, for every finite $J$,
\begin{align*}
\|(L_{A,B}*F)_{(A,B)\in J}\|_{L_p(\mathcal A;\ell_\infty(J))}
\leq&\|(L_{A,B}*F)_{(A,B)\in J}\|_{L_p(\mathcal A_{\mathcal B};\ell_\infty(J))}\\
\leq&C_{n,p}W\|F\|_{L_p(\mathcal A_{\mathcal B})}=C_{n,p}W\|F\|_{L_p(\mathcal A)}.
\end{align*}
Let $F\in L_p(\mathcal A)$ and choose simple functions $F_l$ as above with $\|F_l-F\|_p\to0$. Using \eqref{eq:young}, we have
\begin{align*}
\|(L_{A,B}*(F_l-F))_{(A,B)\in J}\|_{L_p(\mathcal A;\ell_\infty(J))}
\leq&\sum_{(A,B)\in J}\|L_{A,B}\|_{L_1(\mathbb R^n)}\|F_l-F\|_p\to0.
\end{align*}
The estimate follows on passing to the limit and taking the supremum over all finite sets $J$.
\end{proof}

\begin{proof}[Proof of Lemma \ref{lem:unmodulated-maximal} for the Weyl action]
In Theorem \ref{thm:action-transference} take $\mathcal N=L_\infty(\mathbb R^n_\theta)$ and $\alpha_y=\sigma_y$. The kernels $(L_{A,B})_{A\leq B}$ are integrable and compactly supported, and by Section \ref{sec:quantum-setup} the action has all the required properties. The assertion follows from the spatial estimate with the same constant $C_{n,p}W$.
\end{proof}

\subsection{The fixed-kernel limit}\label{sec:fixed-cz}

We shall identify the limit of $L_{A,B}^\sigma$ by first determining the Fourier transform of the principal value distribution associated with $K$.

\begin{lemma}\label{lem:uniform-annular}
For every $\xi\in\mathbb R^n$, we have
$$
\sum_{j\in\mathbb Z}|\widehat K_{2^j}(\xi)|\lesssim_n W.
$$
The function $m_K(\xi):=\sum_{j\in\mathbb Z}\widehat K_{2^j}(\xi)$ represents $\mathcal F(\operatorname{p.v.}K)$ in the sense of tempered distributions. Here the principal value is defined using concentric annuli centered at the origin.
\end{lemma}

\begin{proof}
By the mean zero property of the annular kernel, the inequality $|e^{-{\rm i}\langle y,\xi\rangle}-1|\leq |y||\xi|$ and the $L_1$ estimate in Subsection \ref{sec:nonoscillatory}, we have
\begin{align*}
|\widehat K_N(\xi)|
=&\Big|\int_{\mathbb R^n}K_N(y)\big(e^{-{\rm i}\langle y,\xi\rangle}-1\big) dy\Big|\\
\leq&|\xi|\int_{\mathbb R^n}|y| |K_N(y)| dy\\
\leq&2N|\xi|\|K_N\|_{L_1(\mathbb R^n)}
\lesssim_n N|\xi|W.
\end{align*}
Suppose now that $\xi\ne0$ and let $v:=\xi/|\xi|$. Since $K_N$ is continuously differentiable and compactly supported, integration by parts in this direction yields
\begin{align*}
\widehat{\partial_vK_N}(\xi)
=&-\int_{\mathbb R^n}K_N(y)\partial_v e^{-{\rm i}\langle y,\xi\rangle}dy\\
=&{\rm i}|\xi|\widehat K_N(\xi).
\end{align*}
Consequently, the derivative bound of Subsection \ref{sec:nonoscillatory} gives
\begin{align*}
|\widehat K_N(\xi)|
\leq&|\xi|^{-1}\|\partial_vK_N\|_{L_1(\mathbb R^n)}
\leq |\xi|^{-1}\|\nabla K_N\|_{L_1(\mathbb R^n)}\\
\lesssim&_{n}(N|\xi|)^{-1}W.
\end{align*}
Choose $J\in\mathbb Z$ so that $2^J|\xi|\leq1<2^{J+1}|\xi|$. Summing the first bound up to this scale and the second above it, we have
\begin{align*}
\sum_{j\in\mathbb Z}|\widehat K_{2^j}(\xi)|
\lesssim&_{n} W\Big(\sum_{j\leq J}2^j|\xi|+\sum_{j\geq J+1}(2^j|\xi|)^{-1}\Big)\\
=&W\big(2^{J+1}|\xi|+2^{-J}|\xi|^{-1}\big)\\
\leq&4W.
\end{align*}
For $\xi=0$ all the terms vanish by cancellation. Thus $m_K$ is bounded and measurable, and $m_K(0)=0$.

It remains to prove the assertion concerning $m_K$. We have
\begin{align*}
L_{A,B}(y)
=&\sum_{j=A}^B\big(\rho(2^{-j}y)-\rho(2^{1-j}y)\big)K(y)\\
=&\big(\rho(2^{-B}y)-\rho(2^{1-A}y)\big)K(y).
\end{align*}
Let $\chi_{A,B}(y)$ denote the expression in parentheses. Since $\rho(2^{1-A}y)>0$ implies $|2^{-B}y|<2^{A-B}\leq1$ and hence $\rho(2^{-B}y)=1$, we deduce from the definition of $\rho$ that
$$
0\leq\chi_{A,B}\leq1\quad\text{and}\quad
\chi_{A,B}|_{\{y:2^A\leq|y|\leq2^B\}}=1.
$$
For every $\psi\in\mathcal S(\mathbb R^n)$,
$$
\langle\operatorname{p.v.}K,\psi\rangle
=\int_{|y|\leq1}K(y)\big(\psi(y)-\psi(0)\big)dy
+\int_{|y|>1}K(y)\psi(y)dy.
$$
To see this, integrate first over the complement of a ball about the origin of radius less than one. The integral of the kernel over the annulus thus obtained in the unit ball vanishes. We can therefore replace the test function there by its difference from its value at the origin. Now \eqref{eq:kernel-size} and the mean value theorem give, for $\psi$ as above and $0<r\leq 1$,
$$
\int_{|y|<r}|K(y)||\psi(y)-\psi(0)|dy\lesssim_n W\|\nabla\psi\|_\infty\int_0^r ds=W\|\nabla\psi\|_\infty r.
$$
For $R\geq1$ we use only the finiteness of $M_\psi:=\sup_y |y||\psi(y)|$. In fact,
$$
\int_{|y|>R}|K(y)||\psi(y)|dy\lesssim_n WM_\psi\int_R^\infty\frac{ds}{s^2}=WM_\psi R^{-1}.
$$
This gives the required absolute convergence. Moreover, as $\chi_{A,B}$ is radial, it follows from the hypothesis on $\Omega$ that
$$
\int_{|y|\leq1}L_{A,B}(y)dy=\Big(\int_0^1\chi_{A,B}(re_1)\frac{dr}{r}\Big)\int_{\mathbb S^{n-1}}\Omega(\omega)dS(\omega)=0.
$$
Let $A\leq0\leq B$. We have thus to estimate the integral of the difference of the kernels against the test function diminished by $\psi(0)$ in the unit ball, and against the test function itself outside this ball. It follows that
\begin{align*}
|\langle\operatorname{p.v.}K-L_{A,B},\psi\rangle|
\leq&\int_{|y|\leq1}|1-\chi_{A,B}(y)||K(y)||\psi(y)-\psi(0)|dy\\
&+\int_{|y|>1}|1-\chi_{A,B}(y)||K(y)||\psi(y)|dy\\
\leq&\int_{|y|<2^A}|K(y)||\psi(y)-\psi(0)|dy\\
&+\int_{|y|>2^B}|K(y)||\psi(y)|dy\\
\lesssim&_{n}W\big(2^A\|\nabla\psi\|_\infty+2^{-B}M_\psi\big)\to0.
\end{align*}
This proves that $L_{A,B}\to\operatorname{p.v.}K$ in $\mathcal S'(\mathbb R^n)$ as $A\to-\infty$ and $B\to\infty$. By the absolute summability proved above we also have
$$
\widehat L_{A,B}(\xi)\to m_K(\xi)
\quad\text{and}\quad
|\widehat L_{A,B}(\xi)|\leq C_nW.
$$
By dominated convergence the multipliers converge in the sense of tempered distributions. Continuity of the Fourier transform on that space now gives $\mathcal F(\operatorname{p.v.}K)=m_K$.
\end{proof}

We now return to the operators on the quantum Euclidean space. By Plancherel's theorem the preceding lemma gives the convergence of the annular sums for the exponent two. For the other exponents we shall apply the uniform estimate for these sums to the difference of two partial sums.

\begin{lemma}\label{lem:fixed-cz}
Let $1<p<\infty$. The operators $L_{A,B}^\sigma$ form a uniformly bounded family on $L_p(\mathbb R^n_\theta)$ and have a strong limit as $A\to-\infty$ and $B\to\infty$. This limit, denoted by $T_K^\sigma$, satisfies
$$
\|T_K^\sigma\|_{\mathcal B(L_p(\mathbb R^n_\theta))}\lesssim_{n,p}\|\Omega\|_{C^1(\mathbb S^{n-1})}.
$$
The bounds for the partial sums and their limit are independent of $\theta$.
\end{lemma}

\begin{proof}[Proof of Lemma \ref{lem:fixed-cz}]
Taking a single pair of indices in Lemma \ref{lem:unmodulated-maximal}, we have
\begin{equation}\label{eq:fixed-truncations}
\|L_{A,B}^\sigma\|_{\mathcal B(L_p(\mathbb R^n_\theta))}\lesssim_{n,p} W,\quad\forall A\leq B,
\end{equation}
uniformly in $\theta$.

Consider first $x=U_\theta(f)\in L_2(\mathbb R^n_\theta)$, where $f\in L_2(\mathbb R^n)$. Combining \eqref{eq:convolution-multiplier} with Plancherel's theorem, we obtain
\begin{align*}
\|L_{A,B}^\sigma x-U_\theta(m_K f)\|_2^2
=&\|U_\theta\big((\widehat L_{A,B}-m_K)f\big)\|_2^2\\
=&(2\pi)^n\int_{\mathbb R^n}|\widehat L_{A,B}(\xi)-m_K(\xi)|^2 |f(\xi)|^2 d\xi.
\end{align*}
By Lemma \ref{lem:uniform-annular} the integrand tends to zero pointwise and is bounded by the integrable function $C_nW^2|f|^2$. Thus the annular sums converge to $U_\theta(m_K f)$ in $L_2$ as $A\to-\infty$ and $B\to\infty$ by dominated convergence.

Let now $p\ne2$ and fix $x\in\mathcal S(\mathbb R^n_\theta)$. We shall prove that the partial sums applied to this element form a Cauchy net. In this way we need an estimate at a second exponent only for the partial sums themselves. Choose $1<q<p$ for $p<2$ and $p<q<\infty$ for $p>2$, so that for some $0<\vartheta<1$ we have
$$
\frac{1}{p}=\frac{1-\vartheta}{q}+\frac{\vartheta}{2}.
$$
For the difference $Y:=(L_{A,B}^\sigma-L_{A',B'}^\sigma)x$ we deduce from \eqref{eq:fixed-truncations} that
$$
\|Y\|_q\leq\|L_{A,B}^\sigma x\|_q+\|L_{A',B'}^\sigma x\|_q\lesssim_{n,q}W\|x\|_q.
$$
On the other hand, by the noncommutative H\"older inequality with exponents $q/(1-\vartheta)$ and $2/\vartheta$, we obtain
\begin{align*}
\|Y\|_p
=&\big\||Y|^{1-\vartheta}|Y|^\vartheta\big\|_p\\
\leq&\big\||Y|^{1-\vartheta}\big\|_{q/(1-\vartheta)}\big\||Y|^\vartheta\big\|_{2/\vartheta}\\
=&\|Y\|_q^{1-\vartheta}\|Y\|_2^\vartheta\\
\lesssim&_{n,q}\big(W\|x\|_q\big)^{1-\vartheta}\|Y\|_2^\vartheta\to0
\end{align*}
as $A,A'\to-\infty$ and $B,B'\to\infty$. In fact, the last factor tends to zero by the $L_2$ case. Thus, for every Schwartz element, the net of partial sums converges in $L_p$ by completeness.

Thus for any $1<p<\infty$ we may define $T_K^\sigma x$ on the Schwartz class by the above limit, the limit being taken in $L_2$ when $p=2$. Passing to the limit in \eqref{eq:fixed-truncations}, we get
$$
\|T_K^\sigma x\|_p=\lim_{A\to-\infty, B\to\infty}\|L_{A,B}^\sigma x\|_p\lesssim_{n,p}W\|x\|_p.
$$
Since the Schwartz class is dense, we shall still denote by $T_K^\sigma$ the unique bounded extension to $L_p(\mathbb R^n_\theta)$.

We verify that this extension is the strong limit of the same partial sums. Given $x\in L_p(\mathbb R^n_\theta)$, take a sequence $x_r\in\mathcal S(\mathbb R^n_\theta)$ with $\|x_r-x\|_p\to0$. By the estimates for the two operators applied to the difference, we get
\begin{align*}
\|L_{A,B}^\sigma x-T_K^\sigma x\|_p
\leq&\|L_{A,B}^\sigma(x-x_r)\|_p\\
&+\|T_K^\sigma(x-x_r)\|_p\\
&+\|L_{A,B}^\sigma x_r-T_K^\sigma x_r\|_p\\
\leq& C_{n,p}W\|x-x_r\|_p
+\|L_{A,B}^\sigma x_r-T_K^\sigma x_r\|_p.
\end{align*}
Keeping $r$ fixed, we deduce from the convergence on the Schwartz class that
$$
\limsup_{A\to-\infty, B\to\infty}\|L_{A,B}^\sigma x-T_K^\sigma x\|_p\leq C_{n,p}W\|x-x_r\|_p\to0
$$
as $r\to\infty$. This gives the strong convergence for any $x\in L_p(\mathbb R^n_\theta)$.

We have used the same notation for the operators on the various spaces. We show that they coincide on the intersections. For this purpose we fix $1<p,q<\infty$ and $x\in L_p(\mathbb R^n_\theta)\cap L_q(\mathbb R^n_\theta)$. Since $\sigma_y$ preserves both norms, we have
$$
\int_{\mathbb R^n}|L_{A,B}(y)|\big(\|\sigma_y(x)\|_p+\|\sigma_y(x)\|_q\big)dy
=\|L_{A,B}\|_{L_1(\mathbb R^n)}(\|x\|_p+\|x\|_q)<\infty.
$$
Hence the Bochner integral defining $L_{A,B}^\sigma x$ exists in the intersection with the sum norm. As the inclusion of the intersection into either space commutes with integration, we have one and the same net in both spaces. For $s\in\{p,q\}$, set $z_{A,B}^{(s)}:=L_{A,B}^\sigma x-T_{K,s}^\sigma x$, the second subscript referring to the extension on $L_s$. Then, for each $t>0$, we obtain by Chebyshev's inequality
$$
\tau_\theta\big(\mathbf 1_{(t,\infty)}(|z_{A,B}^{(s)}|)\big)
\leq t^{-s}\|z_{A,B}^{(s)}\|_s^s\to0.
$$
The same net therefore converges in measure to both limits. The measure topology is Hausdorff by \cite[Section 1.5]{FK1986}, so the two extensions agree on the intersection. In particular the symbol on $L_2$ is $m_K$.
\end{proof}

\bigskip
\section{Oscillatory estimates}\label{sec:scalar-estimates}

We group the modulated annular kernels according to the size of the rescaled coefficients. Within one dyadic range of coefficient norms the scale may still be arbitrary. We therefore take the maximal norm over all scales and over all coefficients in that range at the same time. To sum over the ranges it will suffice to gain a negative power of the lower endpoint.

The correlation estimate of Stein and Wainger gives such a bound outside an exceptional set. The difficulty is to estimate the averages over these sets simultaneously, since the set varies with the polynomial. We shall do this by finding a positive majorant independent of both the polynomial and the scale.

Up to Subsection \ref{sec:transference} we use the following notation. Let $(\mathcal M,\tau)$ be either $L_\infty(\mathbb R^n_\theta)$ with its canonical trace or $L_\infty(\mathbb R^n)\overline\otimes\mathcal N$ with the product trace, where $\mathcal N$ is as in Section \ref{sec:positive-estimates}. We take $\sigma$ to be the Weyl action in the first case and spatial translation in the second.

\subsection{Polynomial sublevel sets}

We use two estimates of Stein and Wainger \cite[Propositions 2.1 and 2.2]{SW2001}. The first controls the measure of the set where a derivative of the phase is small. On its complement the second gives a bound for the correlation integral. For a real polynomial $Q(u)=\sum_{|\alpha|\leq m}c_\alpha u^\alpha$, write
$$
\|Q\|_{\mathrm{coef}}:=\sum_{|\alpha|\leq m}|c_\alpha|\quad\text{and}\quad
A(Q):=\sum_{1\leq|\alpha|\leq m}|c_\alpha|.
$$
Let $B_R$ denote the open ball about the origin of radius $R>0$. Suppose that $Q$ is a real polynomial of degree at most $m$, $Q(0)=0$ and $A(Q)>0$. Then, by \cite[Proposition 2.2]{SW2001},
\begin{equation}\label{eq:sublevel-bound}
|\{u\in B_R:|Q(u)|\leq\lambda\}|\lesssim_{n,m,R}\Big(\frac{\lambda}{A(Q)}\Big)^{1/m},
\quad\forall\lambda>0.
\end{equation}
For the second inequality, let $Q$ be a real polynomial of degree at most $D$ and assume that $A(Q)>0$. If $a\in C_c^1(\mathbb R^n)$ is supported in $\overline B_R$, it follows from \cite[Proposition 2.1]{SW2001} that
\begin{equation}\label{eq:oscillatory-bound}
\Big|\int_{\mathbb R^n}e(Q(u))a(u)du\Big|
\lesssim_{n,D,R}A(Q)^{-1/D}
\big(\|a\|_{L_\infty(\mathbb R^n)}+\|\nabla a\|_{L_\infty(\mathbb R^n)}\big).
\end{equation}
To see how these inequalities follow from the estimates on the unit ball with phase $\exp({\rm i}Q)$, put $Q_R(v):=Q(Rv)$. Then $A(Q_R)=\sum_{|\alpha|\geq1}R^{|\alpha|}|c_\alpha|\approx_{m,R}A(Q)$ and
$$
|\{u\in B_R:|Q(u)|\leq\lambda\}|=R^n|\{v\in B_1:|Q_R(v)|\leq\lambda\}|.
$$
For \eqref{eq:oscillatory-bound} we first separate the constant term of the phase and change variables to obtain
$$
\int_{\mathbb R^n}e(Q(u))a(u)du
=R^ne(Q(0))\int_{\mathbb R^n}\exp\big(2\pi{\rm i}(Q_R(v)-Q(0))\big)a(Rv)dv,
$$
where we have $\|a(R\cdot)\|_\infty=\|a\|_\infty$, $\|\nabla(a(R\cdot))\|_\infty=R\|\nabla a\|_\infty$ and $|e(Q(0))|=1$.

\subsection{Correlations of modulated kernels}\label{sec:correlations}

Let $\varphi\in C_c^1(\mathbb R^n)$ be supported in $\overline B_2$. Given $\nu\in\mathbb R^{\Gamma_D}$ and $a>0$, we put
$$
M_\varphi:=\|\varphi\|_{L_\infty(\mathbb R^n)}+\sum_{j=1}^n\|\partial_{u_j}\varphi\|_{L_\infty(\mathbb R^n)}
\quad\text{and}\quad
|\nu|:=\sum_{\alpha\in\Gamma_D}|\nu_\alpha|,
$$
and write
$$
\Phi_{\nu,a}(y):=a^{-n}e\Big(P_\nu\Big(\frac ya\Big)\Big)\varphi\Big(\frac ya\Big).
$$
Stein and Wainger \cite[Lemma 4.1 and Corollary 4.1]{SW2001} estimate $\Phi_{\nu,a}*\widetilde\Phi_{\mu,c}$ when the amplitude is supported in the unit ball and $r\leq|\nu|,|\mu|\leq2r$. The point is that one can choose the exceptional set in terms of the phase at the larger scale alone. In our case, a change of variables reducing the support to the unit ball would multiply each coefficient of degree $k$ by $2^k$, so that the assumption on the norms of the two vectors need no longer hold with a common dyadic interval.

We shall therefore follow the proof of \cite[Lemma 4.1]{SW2001} without making this preliminary change of variables. In order to interchange the two kernels by \eqref{eq:composition-adjoint}, we choose the exceptional sets symmetric with respect to the origin.

\begin{lemma}\label{lem:correlation}
Suppose $r\geq1$ and put $m=n(D-1)$, $b=(m+1)^{-1}$. Given $\nu$ such that $r\leq|\nu|\leq2r$, there is a symmetric measurable subset $E_\nu\subset\overline B_4$ satisfying
\begin{equation}\label{eq:exception-measure}
|E_\nu|\lesssim_{n,D}r^{-1/(2m)}.
\end{equation}
Put
$$
B_{\nu,a}(x):=a^{-n}\Big(r^{-b/2}\mathds{1}_{\overline B_4}\Big(\frac xa\Big)+\mathds{1}_{E_\nu}\Big(\frac xa\Big)\Big),
\quad\forall a>0.
$$
Then for $r\leq|\mu|\leq2r$ and $a,c>0$ we have
\begin{equation}\label{eq:correlation-bound}
|\Phi_{\nu,a}*\widetilde\Phi_{\mu,c}(x)|\lesssim_{n,D}M_\varphi^2\big(B_{\nu,a}(x)+B_{\mu,c}(x)\big).
\end{equation}
\end{lemma}

\begin{proof}
Let us first consider the case $a\leq c$. Put $h:=a/c$ and $z:=x/c$. Making the change of variables $y=au$, we obtain
\begin{equation}\label{eq:scaled-correlation}
\begin{split}
\Phi_{\nu,a}*\widetilde\Phi_{\mu,c}(x)
=&\int_{\mathbb R^n}\Phi_{\nu,a}(y)\overline{\Phi_{\mu,c}(y-x)}dy\\
=&c^{-n}\int_{\mathbb R^n}e\big(P_\nu(u)-P_\mu(hu-z)\big)
\varphi(u)\overline{\varphi(hu-z)}du .
\end{split}
\end{equation}
Write $Q(u):=P_\nu(u)-P_\mu(hu-z)$ and $A_{h,z}(u):=\varphi(u)\overline{\varphi(hu-z)}$. On the support of $A_{h,z}$ we have $|u|\leq2$, $|hu-z|\leq2$ and hence
$$
|z|\leq h|u|+|hu-z|\leq4.
$$
By the product rule and the fact that $0<h\leq1$, we have
\begin{align*}
M_{A_{h,z}}
\leq&\|\varphi\|_\infty^2+(1+h)\|\varphi\|_\infty
\sum_{j=1}^n\|\partial_{u_j}\varphi\|_\infty\\
\leq&M_\varphi^2.
\end{align*}
Here $M_{A_{h,z}}$ denotes the quantity obtained from $M_\varphi$ by replacing $\varphi$ by $A_{h,z}$. Applying \eqref{eq:oscillatory-bound} to the integral in the last member of the formula for the convolution, we get, for $A(Q)>0$,
$$
|\Phi_{\nu,a}*\widetilde\Phi_{\mu,c}(x)|
\lesssim_{n,D} c^{-n}M_\varphi^2 A(Q)^{-1/D}\mathds{1}_{\overline B_4}(z).
$$

We have to estimate the sum of the absolute values of the nonconstant coefficients of the phase from below. If the ratio of the two scales is small, it suffices to estimate the contribution of $P_\mu(hu-z)$ from above. Indeed, writing $\alpha\leq\beta$ if the inequality holds in each coordinate, we have, for $|z|\leq4$,
\begin{align*}
A\big(P_\mu(h\cdot-z)\big)
\leq&\sum_{\beta\in\Gamma_D}|\mu_\beta|
\sum_{\substack{\alpha\leq\beta\\|\alpha|>0}}
\binom{\beta}{\alpha} h^{|\alpha|}|(-z)^{\beta-\alpha}|\\
\leq&h\sum_{\beta\in\Gamma_D}|\mu_\beta|
\sum_{\alpha\leq\beta}\binom{\beta}{\alpha}4^{|\beta|-|\alpha|}\\
=&h\sum_{\beta\in\Gamma_D}5^{|\beta|}|\mu_\beta|\\
\leq&5^Dh|\mu|.
\end{align*}
Put $\eta:=(4\cdot5^D)^{-1}$. If $h\leq\eta$, then
$$
A(Q)\geq|\nu|-5^Dh|\mu|\geq r-2r5^D\eta=\frac r2.
$$
The oscillatory integral estimate now yields
$$
|\Phi_{\nu,a}*\widetilde\Phi_{\mu,c}(x)|
\lesssim_{n,D}c^{-n}M_\varphi^2r^{-1/D}\mathds{1}_{\overline B_4}(z).
$$

It remains to consider $\eta<h\leq1$. As in \cite[(4.4)]{SW2001}, we use the linear coefficients of the difference of the two phases. Since $P_\nu$ has no linear term, we have
$$
\partial_{u_j}Q(0)=-h\partial_{u_j}P_\mu(-z),\quad\forall 1\leq j\leq n.
$$
The right-hand side no longer involves the coefficients at the smaller scale. We can therefore choose the exceptional set once the polynomial at the larger scale is given. For each $\kappa$ with $r\leq|\kappa|\leq2r$, let
$$
E_\kappa^0:=\{z\in\overline B_4:\max_{1\leq j\leq n}|\partial_{u_j}P_\kappa(-z)|\leq r^{1/2}\}
$$
and put
$$
E_\kappa:=E_\kappa^0\cup(-E_\kappa^0).
$$
To estimate the measure of this set, note that the first derivatives have zero constant term. If $e_j$ denotes the $j$th coordinate vector, then
\begin{align*}
\sum_{j=1}^n A(\partial_{u_j}P_\kappa)
=&\sum_{j=1}^n\sum_{\substack{\alpha\in\Gamma_D\\\alpha_j\geq1}}\alpha_j|\kappa_\alpha|\\
=&\sum_{\alpha\in\Gamma_D}|\alpha||\kappa_\alpha|\geq2r,
\end{align*}
since $\partial_{u_j}P_\kappa(u)=\sum_{\alpha_j\geq1}\alpha_j\kappa_\alpha u^{\alpha-e_j}$, the sum being taken over $\alpha\in\Gamma_D$. Thus we can choose $j$ such that $A(\partial_{u_j}P_\kappa)\geq2r/n$. Applying \eqref{eq:sublevel-bound} to this derivative, which has degree at most $D-1$, we obtain
\begin{align*}
|E_\kappa|
\leq&2|E_\kappa^0|\\
\leq&2|\{z\in\overline B_4:|\partial_{u_j}P_\kappa(-z)|\leq r^{1/2}\}|\\
\lesssim&_{n,D}\Big(\frac{r^{1/2}}{2r/n}\Big)^{1/(D-1)}\\
\lesssim&_{n,D}r^{-1/(2(D-1))}\leq r^{-1/(2m)}.
\end{align*}
We apply this construction to the polynomial at the larger scale. By the choice of $E_\mu$ and the formula for the first derivatives of the phase at zero we have, on the complement of this set in $\overline B_4$,
$$
A(Q)\geq\max_{1\leq j\leq n}|\partial_{u_j}Q(0)|>\eta r^{1/2}.
$$
On the other hand, for $E_\mu$ we use \eqref{eq:scaled-correlation} and the inequality $\int_{\mathbb R^n}|A_{h,z}(u)|du\leq|B_2|M_\varphi^2$. It follows from these estimates and the oscillatory integral bound that
$$
|\Phi_{\nu,a}*\widetilde\Phi_{\mu,c}(x)|
\lesssim_{n,D}c^{-n}M_\varphi^2\big(r^{-1/(2D)}\mathds{1}_{\overline B_4}(z)+\mathds{1}_{E_\mu}(z)\big).
$$
Recall that $m+1\geq D$, whence $b\leq1/D$. Replacing the factor of decay in each of the two estimates by the larger one occurring in the definition of the majorant, we get for all the values of $h$ under consideration
\begin{align*}
|\Phi_{\nu,a}*\widetilde\Phi_{\mu,c}(x)|
\lesssim&_{n,D}c^{-n}M_\varphi^2\big(r^{-b/2}\mathds{1}_{\overline B_4}(x/c)+\mathds{1}_{E_\mu}(x/c)\big)\\
=&M_\varphi^2 B_{\mu,c}(x).
\end{align*}
In the remaining case $a>c$ we apply the inequality just proved to the convolution with the two kernels interchanged. Here we use the symmetry of the exceptional set, which implies that $B_{\nu,a}$ is even. Thus
\begin{align*}
|\Phi_{\nu,a}*\widetilde\Phi_{\mu,c}(x)|
=&|\Phi_{\mu,c}*\widetilde\Phi_{\nu,a}(-x)|\\
\lesssim&_{n,D}M_\varphi^2 B_{\nu,a}(-x)\\
=&M_\varphi^2 B_{\nu,a}(x).
\end{align*}
This proves \eqref{eq:correlation-bound}.
\end{proof}

The role of the assumption on the linear terms can be seen already at equal scales, as observed in \cite[Theorem 1 and the ensuing remarks]{SW2001}. Indeed, consider the phase $ru_1$ and put $f_r(u):=e(ru_1)\varphi(u)$. Then
\begin{align*}
(f_r*\widetilde f_r)(z)
=&\int_{\mathbb R^n}e(ru_1)\varphi(u)\overline{e(r(u_1-z_1))\varphi(u-z)}du\\
=&e(rz_1)(\varphi*\widetilde\varphi)(z).
\end{align*}
In particular, the absolute value of the correlation is independent of the coefficient of the linear phase. If $\varphi\ne0$, then by continuity and the identity $(\varphi*\widetilde\varphi)(0)=\|\varphi\|_{L_2(\mathbb R^n)}^2>0$ we can choose $\delta>0$ such that
$$
\int_{B_\delta}|(f_r*\widetilde f_r)(z)|dz
\geq\frac12|B_\delta|\|\varphi\|_{L_2(\mathbb R^n)}^2>0.
$$
The integral of the majorant in \eqref{eq:correlation-bound} is $O_{n,D,\varphi}(r^{-b/2}+r^{-1/(2m)})$ and tends to zero. This rules out the correlation estimate for linear phases. It leaves open the question of how to estimate the corresponding family of truncated singular integrals by a different method.

\subsection{Positive averages over small sets}\label{sec:small-sets}

To estimate the exceptional terms in \eqref{eq:correlation-bound} we shall need a single positive majorant as both the set and the scale vary. We fix $B>0$ and associate with each measurable subset $E\subset B_B$ and each $a>0$ the operator
$$
W_{E,a}x:=a^{-n}\int_{aE}\sigma_y(x)dy .
$$
We refer to Stein and Wainger \cite[Proposition 3.1]{SW2001} for the scalar $L_2$ estimate. What is important for us is that the norm of the whole family tends to zero with the upper bound for the measure of $E$. This accounts for the introduction of the auxiliary exponent in the following lemma.

\begin{lemma}\label{lem:small-set-maximal}
Let $\epsilon\geq0$ and $1<p<\infty$. Given $1<q<\min(p,2)$ we have, for every $x\in L_p(\mathcal M)_+$,
\begin{equation}\label{eq:small-set-bound}
\|(W_{E,a}x)_{a>0,\ E\subset B_B,\ |E|\leq\epsilon}\|_{L_p(\mathcal M;\ell_\infty)}
\lesssim_{n,p,q,B}\epsilon^{1-1/q}\|x\|_{L_p(\mathcal M)}.
\end{equation}
\end{lemma}

\begin{proof}
If $\epsilon=0$, all the averages vanish. Let $\epsilon>0$. We begin with $x\in\mathcal M\cap L_p(\mathcal M)_+$. For fixed $a>0$ and $E\subset B_B$ with $0<s:=|E|\leq\epsilon$, consider the weak-$*$ integral defining $U:=s^{-1}W_{E,a}$ on $\mathcal M$. This map is positive and unital, since
$$
U(1)=s^{-1}a^{-n}\int_{aE}\sigma_y(1)dy=s^{-1}a^{-n}|aE|1=1.
$$
Suppose first that $x=\sum_k t_ke_k$ is a finite positive spectral sum with $\sum_ke_k=1$. Put $d_k:=U(e_k)^{1/2}$, so that $\sum_kd_k^*d_k=U(\sum_ke_k)=1$. The function $t\mapsto t^q$ is operator convex for $1\leq q\leq2$. Hence, by Jensen's inequality \cite[Theorem 2.1(ii)]{HP2003},
\begin{align*}
(Ux)^q
=&\Big(\sum_k t_kd_k^*d_k\Big)^q\\
\leq&\sum_k d_k^*t_k^q d_k
=U\Big(\sum_k t_k^qe_k\Big)=U(x^q).
\end{align*}
The map $U$ being a contraction, the same inequality holds for an arbitrary bounded positive element $x$ by approximation in the operator norm and continuous functional calculus. We recall that for $x^q\in\mathcal M\cap L_{p/q}(\mathcal M)$ the two integrals, the one defined by the predual pairing and the Bochner integral, coincide.

In order to obtain an estimate independent of the shape of the set we use the following lower bound, valid for $|y|\leq Ba$,
$$
\mathsf P_{Ba}(y)=\frac{c_nBa}{((Ba)^2+|y|^2)^{(n+1)/2}}
\geq c_n2^{-(n+1)/2}(Ba)^{-n}.
$$
It follows that $a^{-n}\mathds{1}_{aE}\leq C_{n,B}\mathsf P_{Ba}$. By the positivity of $\sigma_y(x^q)$ and the L\"owner--Heinz inequality with exponent $1/q$, we obtain
\begin{equation}\label{eq:jensen-small-set}
\begin{split}
0\leq W_{E,a}x
=&sUx\\
\leq&s\big(U(x^q)\big)^{1/q}\\
=&s^{1-1/q}\big(W_{E,a}(x^q)\big)^{1/q}\\
\leq&\epsilon^{1-1/q}\big(C_{n,B}\mathsf P_{Ba}^\sigma(x^q)\big)^{1/q}.
\end{split}
\end{equation}
Since $p/q>1$, we can apply Lemma \ref{lem:poisson-maximal}. In view of \eqref{eq:positive-majorant} there exists a positive element $Z\in L_{p/q}(\mathcal M)$ such that
$$
C_{n,B}\mathsf P_{Ba}^\sigma(x^q)\leq Z,\quad\forall a>0,
$$
and
$$
\|Z\|_{L_{p/q}(\mathcal M)}\lesssim_{n,p,q,B}\|x^q\|_{L_{p/q}(\mathcal M)}.
$$
We cannot assume that $Z$ belongs to the algebra of bounded operators. Fix $a>0$ and write $Y:=C_{n,B}\mathsf P_{Ba}^\sigma(x^q)$. Consider the spectral projections $e_M:=\mathds{1}_{[0,M]}(Z)$. We apply the L\"owner--Heinz inequality to the compressions $0\leq e_MYe_M\leq e_MZe_M$. As the compressing projection commutes with the majorant, this gives
$$
(e_MYe_M)^{1/q}\leq(e_MZe_M)^{1/q}=e_MZ^{1/q}e_M.
$$
Now $e_M$ tends strongly to $1$. By the boundedness of $Y$ and the continuity of the functional calculus on uniformly bounded sets for the strong operator topology, $(e_MYe_M)^{1/q}$ tends strongly to $Y^{1/q}$. Taking $\xi\in\operatorname{Dom}(Z^{1/(2q)})$, we deduce that
\begin{align*}
\|Y^{1/(2q)}\xi\|^2
=&\lim_{M\to\infty}\big\langle(e_MYe_M)^{1/q}\xi,\xi\big\rangle\\
\leq&\lim_{M\to\infty}\|e_M Z^{1/(2q)}\xi\|^2\\
=&\|Z^{1/(2q)}\xi\|^2.
\end{align*}
We have thus proved that $Y^{1/q}\leq Z^{1/q}$ in the sense of forms, or equivalently here, since $Y^{1/q}$ is bounded, in the order of the measurable operators. This together with \eqref{eq:jensen-small-set} gives
$$
0\leq W_{E,a}x\leq\epsilon^{1-1/q}Z^{1/q},
\quad\forall a>0,\ E\subset B_B,\ |E|\leq\epsilon.
$$
In writing this we have included the case $|E|=0$, for which $W_{E,a}x=0$. Hence \eqref{eq:positive-majorant} gives
\begin{align*}
\|(W_{E,a}x)_{a>0,\ E\subset B_B,\ |E|\leq\epsilon}\|_{L_p(\mathcal M;\ell_\infty)}
\leq&\epsilon^{1-1/q}\|Z^{1/q}\|_{L_p(\mathcal M)}\\
=&\epsilon^{1-1/q}\|Z\|_{L_{p/q}(\mathcal M)}^{1/q}\\
\lesssim&_{n,p,q,B}\epsilon^{1-1/q}\|x^q\|_{L_{p/q}(\mathcal M)}^{1/q}\\
=&\epsilon^{1-1/q}\|x\|_{L_p(\mathcal M)}.
\end{align*}

Now let $x\in L_p(\mathcal M)_+$ and put $x_M:=\min(x,M)$ by spectral calculus. We have $\|x_M\|_{L_p(\mathcal M)}\leq\|x\|_{L_p(\mathcal M)}$ and $\|x-x_M\|_{L_p(\mathcal M)}^p=\tau((x-M)_+^p)\to0$. Let $F$ be a finite set of admissible pairs. Since the action is isometric,
\begin{align*}
\|(W_{E,a}(x-x_M))_{(E,a)\in F}\|_{L_p(\mathcal M;\ell_\infty)}
\leq&\sum_{(E,a)\in F}\|W_{E,a}(x-x_M)\|_{L_p(\mathcal M)}\\
\leq&\sum_{(E,a)\in F}a^{-n}\int_{aE}\|\sigma_y(x-x_M)\|_{L_p(\mathcal M)}dy\\
=&\sum_{(E,a)\in F}|E|\|x-x_M\|_{L_p(\mathcal M)}\to0.
\end{align*}
We can therefore pass to the limit in the inequality for $x_M$ restricted to $F$. Taking the supremum over $F$ and using \cite[Remark 2.4]{JX2007}, we obtain \eqref{eq:small-set-bound}.
\end{proof}

\subsection{The oscillatory maximal estimate}\label{sec:oscillatory-maximal}

Stein and Wainger \cite[proof of Theorem 1]{SW2001} fix a scale and a polynomial at each point and apply the $TT^*$ method to the operator so obtained. How can we dispense with this pointwise choice? By Lemma \ref{lem:positive-testing} it suffices to estimate a sum of adjoints acting on positive elements. On squaring the norm we get a double sum. The two terms in the estimate of Lemma \ref{lem:correlation} depend each on just one of the two indices. Thus we can sum in the other index and apply Lemma \ref{lem:small-set-maximal} to averages of a single positive element.

\begin{proposition}\label{prop:osc-l2}
Let $r\geq1$ and $m=n(D-1)$. Then, for any $x\in L_2(\mathcal M)$,
\begin{equation}\label{eq:high-L2}
\|((\Phi_{\nu,a})^\sigma x)_{a>0,\ r\leq|\nu|\leq2r}\|_{L_2(\mathcal M;\ell_\infty)}
\lesssim_{n,D}M_\varphi r^{-1/(12m)}\|x\|_{L_2(\mathcal M)} .
\end{equation}
\end{proposition}

\begin{proof}
We can clearly assume $M_\varphi=0$ or $M_\varphi=1$ by homogeneity, and there is nothing to prove in the former case. Let $(\nu_i,a_i)_i$ be any finite subfamily of the parameters in the proposition. We use the notation $f_i:=\Phi_{\nu_i,a_i}$, $T_i:=f_i^\sigma$. For positive $g_i\in L_2(\mathcal M)$ write $G:=\sum_i g_i$. Observe that by the tracial property and H\"older's inequality,
\begin{align*}
0\leq\tau(g_i\sigma_y(g_j))
=&\|\sigma_y(g_j)^{1/2}g_i^{1/2}\|_{L_2(\mathcal M)}^2\\
\leq&\|g_i\|_{L_2(\mathcal M)}\|\sigma_y(g_j)\|_{L_2(\mathcal M)}\\
=&\|g_i\|_{L_2(\mathcal M)}\|g_j\|_{L_2(\mathcal M)}.
\end{align*}
Since $f_i*\widetilde f_j\in L_1(\mathbb R^n)$, the preceding bound justifies pairing the Bochner integral with $g_i$ under the integral sign. It follows from \eqref{eq:composition-adjoint} that
\begin{equation}\label{eq:TT-identity}
\begin{split}
\Big\|\sum_iT_i^*g_i\Big\|_{L_2(\mathcal M)}^2
=&\sum_{i,j}\tau((T_i^*g_i)^*T_j^*g_j)\\
=&\sum_{i,j}\tau(g_iT_iT_j^*g_j)\\
=&\sum_{i,j}\tau(g_i(f_i*\widetilde f_j)^\sigma g_j)\\
=&\sum_{i,j}\int_{\mathbb R^n}(f_i*\widetilde f_j)(y)\tau(g_i\sigma_y(g_j))dy.
\end{split}
\end{equation}
We denote by $B_i:=B_{\nu_i,a_i}$ the corresponding function in Lemma \ref{lem:correlation}. Note that $B_i$ is real and even and consequently $B_i^\sigma$ is selfadjoint on $L_2(\mathcal M)$. Since the trace in the integrand is nonnegative, it follows from \eqref{eq:correlation-bound} that
\begin{equation}\label{eq:positive-TT}
\begin{split}
\Big\|\sum_iT_i^*g_i\Big\|_{L_2(\mathcal M)}^2
\leq&\sum_{i,j}\int_{\mathbb R^n}|(f_i*\widetilde f_j)(y)|\tau(g_i\sigma_y(g_j))dy\\
\lesssim&_{n,D}\sum_{i,j}\tau(g_i(B_i+B_j)^\sigma g_j)\\
=&\sum_i\tau(g_i B_i^\sigma G)+\sum_j\tau(G B_j^\sigma g_j)\\
=&2\sum_i\tau(g_i B_i^\sigma G).
\end{split}
\end{equation}

In this last expression it is the same positive element that occurs in every average. It therefore suffices to find one majorant for $(B_i^\sigma G)_i$. Write $b=(m+1)^{-1}$ and $F_i:=E_{\nu_i}\cap B_4$. Since the boundary of $B_4$ is null, comparison with the Poisson kernel gives
\begin{align*}
B_i^\sigma G
=&r^{-b/2}W_{B_4,a_i}G+W_{F_i,a_i}G\\
\leq&C_n r^{-b/2}\mathsf P_{a_i}^\sigma G+W_{F_i,a_i}G .
\end{align*}
By \eqref{eq:exception-measure} we can take $\epsilon=C_{n,D}r^{-1/(2m)}$ so that $|F_i|\leq\epsilon$ for every $i$. Applying Lemma \ref{lem:small-set-maximal} with $p=2$, $q=3/2$ and $B=4$, we obtain
\begin{align*}
\|(W_{F_i,a_i}G)_i\|_{L_2(\mathcal M;\ell_\infty)}
\lesssim&_{n,D}\epsilon^{1/3}\|G\|_{L_2(\mathcal M)}\\
\lesssim&_{n,D}r^{-1/(6m)}\|G\|_{L_2(\mathcal M)}.
\end{align*}
Combining the preceding estimate with Lemma \ref{lem:poisson-maximal} and using \eqref{eq:positive-majorant}, we can choose $Z_1,Z_2\in L_2(\mathcal M)_+$ such that
$$
C_n\mathsf P_{a_i}^\sigma G\leq Z_1\quad\text{and}\quad W_{F_i,a_i}G\leq Z_2,\quad\forall i,
$$
and
$$
\|Z_1\|_{L_2(\mathcal M)}\lesssim_n\|G\|_{L_2(\mathcal M)}
\quad\text{and}\quad
\|Z_2\|_{L_2(\mathcal M)}\lesssim_{n,D}r^{-1/(6m)}\|G\|_{L_2(\mathcal M)}.
$$
Put $Z:=r^{-b/2}Z_1+Z_2$. Then $B_i^\sigma G\leq Z$ for every $i$. Since $b/2=1/(2(m+1))\geq1/(6m)$ and $r\geq1$, we have
\begin{align*}
\|Z\|_{L_2(\mathcal M)}
\leq&r^{-b/2}\|Z_1\|_{L_2(\mathcal M)}+\|Z_2\|_{L_2(\mathcal M)}\\
\lesssim&_{n,D}(r^{-b/2}+r^{-1/(6m)})\|G\|_{L_2(\mathcal M)}\\
\lesssim&_{n,D}r^{-1/(6m)}\|G\|_{L_2(\mathcal M)}.
\end{align*}
We can now use the same majorant for all the terms on the right hand side of \eqref{eq:positive-TT}. Summing the positive elements before applying H\"older's inequality, we obtain
\begin{align*}
\Big\|\sum_iT_i^*g_i\Big\|_{L_2(\mathcal M)}^2
\lesssim&_{n,D}\sum_i\tau(g_i B_i^\sigma G)\\
\leq&\sum_i\tau(g_i Z)=\tau(GZ)\\
\leq&\|G\|_{L_2(\mathcal M)}\|Z\|_{L_2(\mathcal M)}\\
\lesssim&_{n,D}r^{-1/(6m)}\Big\|\sum_i g_i\Big\|_{L_2(\mathcal M)}^2 .
\end{align*}
Observe that the norm on the right is that of the sum of the positive elements. Taking square roots we are therefore in a position to apply Lemma \ref{lem:positive-testing}, which gives
$$
\|(T_i x)_i\|_{L_2(\mathcal M;\ell_\infty)}\lesssim_{n,D}r^{-1/(12m)}\|x\|_{L_2(\mathcal M)}.
$$
Since the constant does not depend on the number or the choice of the parameters, we may take the supremum over the finite subfamilies. On restoring $M_\varphi$ we get \eqref{eq:high-L2}.
\end{proof}

To pass from $p=2$ to the other exponents, we interpolate the preceding estimate with a uniform bound obtained from the Poisson kernel.

\begin{theorem}\label{thm:high-maximal}
For $r\geq1$ and $1<p<\infty$, put
$$
c_{n,D,p}:=\frac{\min(p-1,(p-1)^{-1})}{12n(D-1)}.
$$
Then for every $x\in L_p(\mathcal M)$ we have
\begin{equation}\label{eq:high-bound}
\|((\Phi_{\nu,a})^\sigma x)_{a>0,\ r\leq|\nu|\leq2r}\|_{L_p(\mathcal M;\ell_\infty)}
\lesssim_{n,D,p}M_\varphi r^{-c_{n,D,p}}\|x\|_{L_p(\mathcal M)} .
\end{equation}
\end{theorem}

\begin{proof}
Except for the trivial case $M_\varphi=0$, we may assume by homogeneity that $M_\varphi=1$. Given any finite number of pairs $(\nu_i,a_i)_i$ satisfying the conditions of the theorem, we have, by the choice of $\varphi$,
\begin{align*}
|\Phi_{\nu_i,a_i}(y)|
\leq&a_i^{-n}\mathds{1}_{\overline B_{2a_i}}(y)\\
\leq&C_n\mathsf P_{a_i}(y).
\end{align*}
Consequently the operators $T_i:=(\Phi_{\nu_i,a_i})^\sigma$ satisfy, by Lemma \ref{lem:complex-domination},
\begin{equation}\label{eq:high-rough}
\|(T_i x)_i\|_{L_q(\mathcal M;\ell_\infty)}\lesssim_{n,q}\|x\|_{L_q(\mathcal M)},
\quad\forall 1<q<\infty.
\end{equation}
For interpolation we note that the $L_2$ and $L_q$ realizations of $T_i$ agree on $L_2(\mathcal M)\cap L_q(\mathcal M)$. Indeed, the Bochner integral for $T_i x$ converges in the norm of the intersection.

When $p=2$, the conclusion of Proposition \ref{prop:osc-l2} is precisely \eqref{eq:high-bound}. For $p\ne2$, put
$$
(q,\gamma):=
\begin{cases}
(2p/(p+1),p-1),&1<p<2,\\
(2p,1/(p-1)),&2<p<\infty.
\end{cases}
$$
In either case we have $q>1$, $0<\gamma<1$ and
$$
\frac{1-\gamma}{q}+\frac\gamma2=
\begin{cases}
\dfrac{(2-p)(p+1)+p(p-1)}{2p},&1<p<2,\\[4pt]
\dfrac{p-2+p}{2p(p-1)},&2<p<\infty
\end{cases}
=\frac1p.
$$
By the factorization formula, adjoining zero entries to the finite family leaves its maximal norm unchanged. We can therefore use the interpolation identities in \cite[(1.1) and Proposition 2.5]{JX2007} for the domain and the range of the operator. Interpolating between \eqref{eq:high-rough} and \eqref{eq:high-L2}, we obtain
\begin{align*}
\|(T_i x)_i\|_{L_p(\mathcal M;\ell_\infty)}
\lesssim&_{n,D,p}1^{1-\gamma}\big(r^{-1/(12n(D-1))}\big)^\gamma\|x\|_{L_p(\mathcal M)}\\
=&r^{-c_{n,D,p}}\|x\|_{L_p(\mathcal M)}.
\end{align*}
Since the bound is independent of the finite subfamily, we may take the supremum over all such subfamilies. The theorem follows on restoring the factor $M_\varphi$.
\end{proof}

\bigskip
\section{The polynomial maximal theorem}\label{sec:assembly}

We now estimate the maximal norm of the annular sums. The annuli on which the phase is small depend on the polynomial. For each polynomial they form an interval of scales, so we can treat their unmodulated sum by a single maximal truncation estimate. For the other annuli we use Theorem \ref{thm:high-maximal}, grouping the terms by the size of the rescaled coefficients. Once the annular sums have been estimated, two applications of Poisson domination will account for the two radii of a sharp truncation.

In the first two subsections we take $(\mathcal M,\tau)$ and $\sigma$ as in Section \ref{sec:scalar-estimates}. For an index set $I$, we use the notation
$$
\mathcal X_p(I):=L_p(\mathcal M;\ell_\infty(I))\quad\text{and}\quad W:=\|\Omega\|_{C^1(\mathbb S^{n-1})}.
$$
We suppress $I$ in the norm when the family is specified.

\subsection{Summation over the annuli}

Following Stein and Wainger \cite[Section 5]{SW2001}, we group the annular operators according to the dyadic interval containing the norm of the rescaled coefficients. Recall the radial cutoff $\rho$ and the kernels $K_N$ of Subsection \ref{sec:nonoscillatory}. We shall use the amplitude
\begin{equation}\label{eq:angular-amplitude}
\varphi(u):=[\rho(u)-\rho(2u)]K(u).
\end{equation}
For $|u|<1/2$ and for $|u|>2$ the two terms in brackets agree. Extending $\varphi$ by zero at the origin, we thus obtain a function in $C_c^1(\mathbb R^n)$ supported in $\{u:1/2\leq |u|\leq2\}$. Since $\rho$ depends only on $n$, it follows from the product rule and \eqref{eq:kernel-size} that
\begin{align*}
M_\varphi
\leq&\sup_{1/2\leq|u|\leq2}|K(u)|+
\sum_{i=1}^n\sup_{1/2\leq|u|\leq2}
\big|\partial_i\big([\rho(u)-\rho(2u)]K(u)\big)\big|\\
\lesssim&_{n}\sup_{1/2\leq|u|\leq2}(|K(u)|+|\nabla K(u)|)\\
\lesssim&_{n}W.
\end{align*}
For $a\in\mathbb R^{\Gamma_D}$ and $j\in\mathbb Z$, define
$$
V_j(a):=\sum_{\alpha\in\Gamma_D}|a_\alpha|2^{j|\alpha|}\quad\text{and}\quad
k_{a,j}(y):=e(P_a(y))K_{2^j}(y).
$$
Note that $V_j(a)$ is the sum of the absolute values of the coefficients of $P_a(2^j\cdot)$. Since $|\alpha|\geq2$, we have
\begin{equation}\label{eq:scale-growth}
V_{j+1}(a)=\sum_{\alpha\in\Gamma_D}2^{|\alpha|}|a_\alpha|2^{j|\alpha|}\geq4V_j(a).
\end{equation}
If $a\ne0$, each interval $[2^\ell,2^{\ell+1})$, $\ell\in\mathbb Z$, contains at most one member of $(V_j(a))_j$. This observation will allow us to take the maximal norm over the scales before we sum over the coefficient ranges. For $\ell<0$ we subtract the unmodulated kernel and estimate the difference.

\begin{lemma}\label{lem:low-errors}
Let $1<p<\infty$ and let $\ell\in\mathbb Z$ satisfy $\ell<0$. For every $x\in L_p(\mathcal M)$ we have
\begin{equation}\label{eq:low-error-bound}
\|(((e(P_a)-1)K_{2^j})^\sigma x)_{a,j:\ 2^\ell\leq V_j(a)<2^{\ell+1}}\|_{\mathcal X_p}
\lesssim_{n,D,p}2^\ell W\|x\|_{L_p(\mathcal M)}.
\end{equation}
\end{lemma}

\begin{proof}
The support of $K_{2^j}$ is contained in $\{y:2^{j-1}\leq|y|\leq2^{j+1}\}$. On this annulus we have
\begin{align*}
|P_a(y)|
\leq&\sum_{\alpha\in\Gamma_D}|a_\alpha||y|^{|\alpha|}\\
\leq&\sum_{\alpha\in\Gamma_D}|a_\alpha|2^{(j+1)|\alpha|}\\
\leq&2^D V_j(a).
\end{align*}
If $V_j(a)<2^{\ell+1}$, it follows from $|e(s)-1|\leq2\pi|s|$ and \eqref{eq:kernel-size} that
\begin{align*}
|(e(P_a(y))-1)K_{2^j}(y)|
\leq&2\pi|P_a(y)||K_{2^j}(y)|\\
\lesssim&_{n,D} V_j(a)W2^{-jn}\mathds{1}_{\overline B_{2^{j+1}}}(y)\\
\lesssim&_{n,D}2^\ell W2^{-jn}\mathds{1}_{\overline B_{2^{j+1}}}(y).
\end{align*}
For the Poisson kernel $\mathsf P_{2^j}$ on $\overline B_{2^{j+1}}$ we recall from Subsection \ref{sec:nonoscillatory} that
$$
\mathsf P_{2^j}(y)\geq c_n5^{-(n+1)/2}2^{-jn},\quad\forall y\in\overline B_{2^{j+1}}.
$$
Combining the preceding inequalities, we get
$$
|(e(P_a(y))-1)K_{2^j}(y)|\lesssim_{n,D}2^\ell W\mathsf P_{2^j}(y).
$$
By Lemma \ref{lem:complex-domination} applied at the scales $2^j$, we obtain \eqref{eq:low-error-bound}.
\end{proof}

For the indices satisfying $V_j(a)<1$ we sum the unmodulated terms before estimating them. Indeed, by \eqref{eq:scale-growth} these indices form an interval, so Lemma \ref{lem:unmodulated-maximal} applies to their sum. The two estimates to be summed over the dyadic ranges of the coefficients are those of the last lemma and Theorem \ref{thm:high-maximal}.

\begin{theorem}\label{thm:dyadic-maximal}
For $1<p<\infty$ and $x\in L_p(\mathcal M)$,
\begin{equation}\label{eq:dyadic-bound}
\Big\|\Big(\sum_{j=A}^B k_{a,j}^\sigma x\Big)_{a\in\mathbb R^{\Gamma_D},\ A,B\in\mathbb Z,\ A\leq B}\Big\|_{\mathcal X_p}
\lesssim_{n,D,p}W\|x\|_{L_p(\mathcal M)}.
\end{equation}
\end{theorem}

\begin{proof}
It suffices to consider an arbitrary finite set $F$ of indices $t=(a,A,B)$ in \eqref{eq:dyadic-bound} and to show that the constant can be chosen independently of the set. For each $t\in F$ let
$$
J_t:=\{j\in[A,B]\cap\mathbb Z:V_j(a)<1\}
$$
and
$$
J_{t,\ell}:=\{j\in[A,B]\cap\mathbb Z:2^\ell\leq V_j(a)<2^{\ell+1}\},\quad\forall\ell\in\mathbb Z.
$$
We write $U_t:=\sum_{j\in J_t}K_{2^j}^\sigma x$ and put
$$
X_{t,\ell}:=
\begin{cases}
\displaystyle\sum_{j\in J_{t,\ell}}((e(P_a)-1)K_{2^j})^\sigma x,&\ell<0,\\
\displaystyle\sum_{j\in J_{t,\ell}}k_{a,j}^\sigma x,&\ell\geq0.
\end{cases}
$$
We take empty sums to be zero. If $a\ne0$, the nonempty sets $J_{t,\ell}$ form a partition of $[A,B]\cap\mathbb Z$, and $J_t$ is the union of those sets with $\ell<0$. If $a=0$, then all the sets $J_{t,\ell}$ are empty, whereas $J_t=[A,B]\cap\mathbb Z$ and $k_{a,j}=K_{2^j}$. Thus in both cases we can write
\begin{align*}
\sum_{j=A}^B k_{a,j}^\sigma x
=&\sum_{j\in J_t}K_{2^j}^\sigma x
+\sum_{\ell<0}\sum_{j\in J_{t,\ell}}((e(P_a)-1)K_{2^j})^\sigma x\\
&+\sum_{\ell\geq0}\sum_{j\in J_{t,\ell}}k_{a,j}^\sigma x\\
=&U_t+\sum_{\ell\in\mathbb Z}X_{t,\ell}.
\end{align*}
Let us recall a simple consequence of the factorization of the maximal norm. We may repeat or omit any number of coordinates, or insert zeros, without increasing the norm. In fact it suffices to perform the same operations on the middle factors, leaving the two outside factors unchanged. Now $J_t$ is either empty or an interval, and $|J_{t,\ell}|\leq1$. Applying Lemmas \ref{lem:unmodulated-maximal} and \ref{lem:low-errors}, respectively, we get
$$
\|(U_t)_{t\in F}\|_{\mathcal X_p(F)}\lesssim_{n,p}W\|x\|_{L_p(\mathcal M)}
$$
and
$$
\|(X_{t,\ell})_{t\in F}\|_{\mathcal X_p(F)}\lesssim_{n,D,p}2^\ell W\|x\|_{L_p(\mathcal M)},\quad\forall\ell<0.
$$
For $X_{t,\ell}$ with $\ell\geq0$ we argue as follows. If the index set is nonempty, let $j\in J_{t,\ell}$ be its only element. Put $N:=2^j$ and $\nu_\alpha:=N^{|\alpha|}a_\alpha$. Then
$$
|\nu|=\sum_{\alpha\in\Gamma_D}N^{|\alpha|}|a_\alpha|=V_j(a)\in[2^\ell,2^{\ell+1})
$$
and
$$
P_\nu(y/N)=\sum_{\alpha\in\Gamma_D}N^{|\alpha|}a_\alpha(y/N)^\alpha=P_a(y).
$$
The same change of scale applies to the amplitude. Indeed, since $K$ is homogeneous of degree minus the dimension, we deduce from \eqref{eq:angular-amplitude} that
\begin{align*}
N^{-n}\varphi(y/N)
=&N^{-n}[\rho(y/N)-\rho(2y/N)]K(y/N)\\
=&[\rho(y/N)-\rho(2y/N)]K(y)\\
=&K_N(y).
\end{align*}
Multiplying by the exponential of the phase computed above, we find that
$$
\Phi_{\nu,N}(y)=e(P_\nu(y/N))N^{-n}\varphi(y/N)=e(P_a(y))K_N(y)=k_{a,j}(y).
$$
Thus, apart from zero entries, the family to be estimated is obtained by selecting coordinates in the family of Theorem \ref{thm:high-maximal} for $r=2^\ell$. By the preceding observation on factorizations and the inequality $M_\varphi\lesssim_n W$,
\begin{align*}
\|(X_{t,\ell})_{t\in F}\|_{\mathcal X_p(F)}
\leq&\|((\Phi_{\nu,s})^\sigma x)_{s>0,\ 2^\ell\leq|\nu|\leq2^{\ell+1}}\|_{\mathcal X_p}\\
\lesssim&_{n,D,p}M_\varphi2^{-c_{n,D,p}\ell}\|x\|_{L_p(\mathcal M)}\\
\lesssim&_{n,D,p}2^{-c_{n,D,p}\ell}W\|x\|_{L_p(\mathcal M)},\quad\forall\ell\geq0.
\end{align*}
For fixed $F$ only finitely many of the families in the sum are nonzero. Since
$$
\sum_{\ell<0}2^\ell=1\quad\text{and}\quad\sum_{\ell\geq0}2^{-c_{n,D,p}\ell}=\frac1{1-2^{-c_{n,D,p}}},
$$
we deduce from the triangle inequality and the estimates above that
\begin{align*}
\Big\|\Big(\sum_{j=A}^Bk_{a,j}^\sigma x\Big)_{t\in F}\Big\|_{\mathcal X_p(F)}
\leq&\|(U_t)_{t\in F}\|_{\mathcal X_p(F)}
+\sum_{\ell\in\mathbb Z}\|(X_{t,\ell})_{t\in F}\|_{\mathcal X_p(F)}\\
\lesssim&_{n,D,p}W\|x\|_{L_p(\mathcal M)}
\Big(1+\sum_{\ell<0}2^\ell+\sum_{\ell\geq0}2^{-c_{n,D,p}\ell}\Big)\\
\lesssim&_{n,D,p}W\|x\|_{L_p(\mathcal M)}.
\end{align*}
The right-hand side is independent of $F$. Taking the supremum over all finite subfamilies and using \cite[Proposition 2.1(ii) and Remark 2.4]{JX2007}, we obtain \eqref{eq:dyadic-bound}.
\end{proof}

\subsection{Sharp truncations}\label{sec:sharp-truncations}

We pass to arbitrary truncations by writing the characteristic function of the annulus as the difference of two characteristic functions of balls. We then replace each of the latter by a smooth cut-off at the corresponding dyadic scale. The two errors can be estimated separately, even when the smooth cut-offs coincide. This will prove Theorem \ref{thm:general-maximal} for the Weyl action and give the estimate for translations which we shall use in the transference argument.

\begin{theorem}\label{thm:main-maximal}
Suppose that \eqref{eq:kernel} holds, $n,D\geq2$ and $1<p<\infty$. Let $I$ consist of the triples $(a,\varepsilon,R)$ with $a\in\mathbb R^{\Gamma_D}$ and $0<\varepsilon<R<\infty$. If $(\mathcal M,\tau)$ is either of the two algebras considered in Section \ref{sec:scalar-estimates}, then for any $x\in L_p(\mathcal M)$ we have
\begin{equation}\label{eq:qm-main-bound}
\Big\|\Big(\int_{\varepsilon<|y|<R}e(P_a(y))K(y)\sigma_y(x) dy\Big)_{(a,\varepsilon,R)\in I}\Big\|_{\mathcal X_p(I)}
\lesssim_{n,D,p}W\|x\|_{L_p(\mathcal M)}.
\end{equation}
The implicit constant can be chosen independently of $\theta$ in the case of the Weyl action and of $\mathcal N$ in the case of translations. We may also restrict the monomials occurring in the phase to any given subset of $\Gamma_D$ without changing the constant.
\end{theorem}

\begin{proof}
Let $0<\varepsilon<R<\infty$. For the moment we keep both radii fixed. We first verify that the kernel in the above formula is integrable. Indeed, taking into account that $|e(P_a)|=1$, we have
\begin{align*}
\|\mathds{1}_{(\varepsilon,R)}(|\cdot|)e(P_a)K\|_{L_1(\mathbb R^n)}
=&\int_\varepsilon^R\int_{\mathbb S^{n-1}}r^{-n}|\Omega(\omega)|r^{n-1}d\omega dr\\
=&\|\Omega\|_{L_1(\mathbb S^{n-1})}\log(R/\varepsilon).
\end{align*}
Hence the convolution in Section \ref{sec:positive-estimates} defines the truncated integral for either action.

Let $A\leq B$ be the integers determined by
$$
2^A\leq\varepsilon<2^{A+1}\quad\text{and}\quad 2^B\leq R<2^{B+1}.
$$
Summing the differences of the radial cutoffs, we obtain
\begin{align*}
\sum_{j=A+1}^B K_{2^j}(y)
=&\sum_{j=A+1}^B[\rho(y/2^j)-\rho(y/2^{j-1})]K(y)\\
=&[\rho(y/2^B)-\rho(y/2^A)]K(y),
\end{align*}
where for $A=B$ both sides are zero. For $i\in\mathbb Z$ and $2^i\leq s<2^{i+1}$, put
$$
D_{s,i}(y):=[\mathds{1}_{B_s}(y)-\rho(y/2^i)]K(y).
$$
The expression in brackets vanishes for $|y|<2^i$ and for $|y|>2^{i+1}$. On the intervening annulus its modulus is at most one. By the size estimate for $K$ and the lower bound for the Poisson kernel, we have
\begin{align*}
|e(P_a(y))D_{s,i}(y)|
=&|D_{s,i}(y)|\\
\leq&\|\Omega\|_{L_\infty(\mathbb S^{n-1})}2^{-in}\mathds{1}_{[2^i,2^{i+1}]}(|y|)\\
\lesssim&_{n}\|\Omega\|_{L_\infty(\mathbb S^{n-1})}\mathsf P_{2^i}(y).
\end{align*}
Since $\mathds{1}_{(\varepsilon,R)}(|y|)=\mathds{1}_{B_R}(y)-\mathds{1}_{B_\varepsilon}(y)$ almost everywhere, we can now write
\begin{align*}
\mathds{1}_{(\varepsilon,R)}(|y|)e(P_a(y))K(y)
=&e(P_a(y))[\rho(y/2^B)-\rho(y/2^A)]K(y)\\
&+e(P_a(y))D_{R,B}(y)-e(P_a(y))D_{\varepsilon,A}(y)\\
=&\sum_{j=A+1}^B k_{a,j}(y)+e(P_a(y))D_{R,B}(y)-e(P_a(y))D_{\varepsilon,A}(y).
\end{align*}
Here the first sum is understood to be zero for $A=B$.

It suffices therefore to estimate either of the last two terms with the radius left arbitrary. Applying Lemma \ref{lem:complex-domination} to the family of kernels indexed by $(a,i,s)$, where $2^i\leq s<2^{i+1}$, we get
$$
\|((e(P_a)D_{s,i})^\sigma x)_{a,i,s:\ 2^i\leq s<2^{i+1}}\|_{\mathcal X_p}
\lesssim_{n,p}\|\Omega\|_{L_\infty(\mathbb S^{n-1})}\|x\|_{L_p(\mathcal M)}.
$$
Writing $T_{a,\varepsilon,R}x$ for the integral in \eqref{eq:qm-main-bound} and recalling that for each triple in $I$ we have chosen $A=A(\varepsilon)$ and $B=B(R)$, we deduce from the decomposition above, \eqref{eq:dyadic-bound} and the preceding inequality that
\begin{align*}
\|(T_{a,\varepsilon,R}x)_{(a,\varepsilon,R)\in I}\|_{\mathcal X_p(I)}
\leq&\Big\|\Big(\sum_{j=A+1}^B k_{a,j}^\sigma x\Big)_{(a,\varepsilon,R)\in I}\Big\|_{\mathcal X_p(I)}\\
&+\|((e(P_a)D_{R,B})^\sigma x)_{(a,\varepsilon,R)\in I}\|_{\mathcal X_p(I)}\\
&+\|((e(P_a)D_{\varepsilon,A})^\sigma x)_{(a,\varepsilon,R)\in I}\|_{\mathcal X_p(I)}\\
\lesssim&_{n,D,p}W\|x\|_{L_p(\mathcal M)}
+\|\Omega\|_{L_\infty(\mathbb S^{n-1})}\|x\|_{L_p(\mathcal M)}\\
\lesssim&_{n,D,p}W\|x\|_{L_p(\mathcal M)}.
\end{align*}
To restrict the set of monomials, we set the coefficients of the omitted monomials equal to zero.
\end{proof}

\begin{proof}[Proof of Theorem \ref{thm:general-maximal}]
In Theorem \ref{thm:main-maximal} take $\mathcal M=L_\infty(\mathbb R^n_\theta)$ and let $\sigma$ be the Weyl action. For each $i=(a,\varepsilon,R)\in I$ the integral in \eqref{eq:qm-main-bound} is precisely $C^\theta_{a;\varepsilon,R}x$, by \eqref{eq:general-operator}. We therefore have
$$
\|(C^\theta_{a;\varepsilon,R}x)_{(a,\varepsilon,R)\in I}\|_{L_p(\mathbb R^n_\theta;\ell_\infty)}
\lesssim_{n,D,p}W\|x\|_p.
$$
Recalling that $W=\|\Omega\|_{C^1(\mathbb S^{n-1})}$ and that the bound is uniform in $\theta$, we obtain \eqref{eq:main-bound}.
\end{proof}

\subsection{Maximal estimates for actions of \texorpdfstring{$\mathbb R^n$}{Rn}}\label{sec:transference}

Let $(\mathcal N,\tau)$ be a semifinite von Neumann algebra. Suppose that $\alpha$ is an action of $\mathbb R^n$ by trace-preserving normal $*$-automorphisms and that its orbits are strongly continuous on $L_r(\mathcal N)$ for $1\leq r<\infty$. We now apply the spatial translation estimate of Theorem \ref{thm:main-maximal} in conjunction with Theorem \ref{thm:action-transference} to obtain the following consequence for $\alpha$.

\begin{corollary}\label{cor:action-maximal}
Suppose $1<p<\infty$. Under assumption \eqref{eq:kernel}, the operators defined by \eqref{eq:general-operator} with $\alpha_y$ in place of $\sigma_y$ satisfy \eqref{eq:main-bound} on $L_p(\mathcal N)$.
\end{corollary}

\begin{proof}
For $i=(a,\varepsilon,R)$ write $k_i(y):=\mathds{1}_{(\varepsilon,R)}(|y|)e(P_a(y))K(y)$. Each of these kernels has compact support contained in $\overline B_R$. We need only the integrability of each kernel separately in applying the transference theorem. In fact,
$$
\|k_i\|_{L_1(\mathbb R^n)}=\|\Omega\|_{L_1(\mathbb S^{n-1})}\log(R/\varepsilon)
$$
by the computation in the proof of Theorem \ref{thm:main-maximal}. The uniform estimate required in \eqref{eq:semicommutative-input} follows from the same theorem applied to translations, with $A_p=C_{n,D,p}\|\Omega\|_{C^1(\mathbb S^{n-1})}$. Thus Theorem \ref{thm:action-transference} yields
$$
\|((k_i)^\alpha x)_i\|_{L_p(\mathcal N;\ell_\infty)}
\leq C_{n,D,p}\|\Omega\|_{C^1(\mathbb S^{n-1})}\|x\|_{L_p(\mathcal N)},
$$
where $(k_i)^\alpha x:=\int_{\mathbb R^n}k_i(y)\alpha_y(x)dy$. Thus \eqref{eq:main-bound} holds for $\alpha$.
\end{proof}

\bigskip
\section{Principal values}\label{sec:limits}

We turn to the principal values. For a fixed polynomial we shall verify the Cauchy criterion on Schwartz elements and appeal to Theorem \ref{thm:general-maximal} to extend the result to $L_p$. Only in dealing with the integral near the origin shall we need to fix the coefficients.

In what follows $1<p<\infty$ is fixed and we write
$$
\mathcal X_p(I):=L_p(\mathbb R^n_\theta;\ell_\infty(I))\quad\text{and}\quad W:=\|\Omega\|_{C^1(\mathbb S^{n-1})}.
$$
As before, we suppress $I$ when the family is specified.

\subsection{Estimates near zero and at infinity}

We record for later use the elementary inequalities, valid for any finite family $(Y_i)_{i\in F}\subset L_p(\mathbb R^n_\theta)$,
$$
\max_{i\in F}\|Y_i\|_p\leq\|(Y_i)_{i\in F}\|_{\mathcal X_p(F)}
\leq\sum_{i\in F}\|Y_i\|_p.
$$
For the first one it suffices to retain a single coordinate in a factorization. The second follows from the triangle inequality since a family with only one nonzero entry has the norm of that entry. In particular, on a fixed finite set of indices convergence in each coordinate implies convergence in the maximal norm.

We begin with the estimate at infinity. For this purpose we need the decay of the norm of the Poisson operator from $L_1$ to $L_p$. We deduce it from the corresponding estimate from $L_1$ to $L_\infty$.

\begin{lemma}\label{lem:poisson-smoothing}
Let $A_n:=(2\pi)^{-n}\int_{\mathbb R^n}\exp(-|\xi|)d\xi$. For each $t>0$ the Poisson averages satisfy the following inequalities.

\noindent\textup{(i)} For every $x\in L_1(\mathbb R^n_\theta)$ we have
\begin{equation}\label{eq:Lone-Linfty}
\|\mathsf P_t^\sigma x\|_\infty\leq A_nt^{-n}\|x\|_1.
\end{equation}

\noindent\textup{(ii)} For every $G\in L_1(\mathbb R^n_\theta)_+$ we have
\begin{equation}\label{eq:Lone-Lp}
\|\mathsf P_t^\sigma G\|_p
\leq A_n^{1-\frac1p}t^{-n(1-\frac1p)}\|G\|_1.
\end{equation}
\end{lemma}

\begin{proof}
In the Fourier transform formula for the Poisson kernel in \cite[Proposition 8.18(b)]{K2016}, we divide the frequency variable by $2\pi$ to obtain
$$
\widehat{\mathsf P_t}(\xi)=\exp(-t|\xi|).
$$

We first prove \eqref{eq:Lone-Linfty} for a Schwartz element $x=U_\theta(f)$, where $f\in\mathcal S(\mathbb R^n)$. By \eqref{eq:weyl-coefficient} and the unitarity of $U_\theta(\xi)$ we have
$$
|f(\xi)|=(2\pi)^{-n}|\tau_\theta(xU_\theta(\xi)^*)|\leq(2\pi)^{-n}\|x\|_1.
$$
By \eqref{eq:convolution-multiplier}, $\mathsf P_t^\sigma x$ is the Weyl integral of the integrable function $\exp(-t|\xi|)f(\xi)$. Applying the norm estimate for this integral and making the change of variables $\zeta=t\xi$, we get
\begin{align*}
\|\mathsf P_t^\sigma x\|_\infty
=&\|U_\theta(\exp(-t|\cdot|)f)\|_\infty\\
\leq&\int_{\mathbb R^n}\exp(-t|\xi|)|f(\xi)|d\xi\\
\leq&(2\pi)^{-n}\|x\|_1\int_{\mathbb R^n}\exp(-t|\xi|)d\xi\\
=&(2\pi)^{-n}t^{-n}\|x\|_1\int_{\mathbb R^n}\exp(-|\zeta|)d\zeta\\
=&A_nt^{-n}\|x\|_1.
\end{align*}

To pass to $L_1$, let $x\in L_1$ and choose a sequence of Schwartz elements such that $x_k\to x$ in $L_1$. By \eqref{eq:young} and the estimate just proved, we have
$$
\|\mathsf P_t^\sigma x_k-\mathsf P_t^\sigma x\|_1\leq\|x_k-x\|_1\to0
$$
and
$$
\|\mathsf P_t^\sigma x_k-\mathsf P_t^\sigma x_l\|_\infty\leq A_nt^{-n}\|x_k-x_l\|_1\to0
$$
as $k,l\to\infty$. Denote by $h$ the limit of $\mathsf P_t^\sigma x_k$ in operator norm. By \cite[Section 1.5 and Lemma 3.1]{FK1986} both norm convergences imply convergence in measure. Since the measure topology is Hausdorff, $h=\mathsf P_t^\sigma x$. Hence
$$
\|\mathsf P_t^\sigma x\|_\infty=\lim_{k\to\infty}\|\mathsf P_t^\sigma x_k\|_\infty\leq A_nt^{-n}\lim_{k\to\infty}\|x_k\|_1=A_nt^{-n}\|x\|_1.
$$

To prove \eqref{eq:Lone-Lp}, suppose that $G\geq0$. Positivity gives $\mathsf P_t^\sigma G\geq0$, and it follows from \eqref{eq:trace-invariance} that
\begin{align*}
\tau_\theta(\mathsf P_t^\sigma G)
=&\int_{\mathbb R^n}\mathsf P_t(y)\tau_\theta(\sigma_y(G))dy\\
=&\tau_\theta(G)\int_{\mathbb R^n}\mathsf P_t(y)dy
=\tau_\theta(G).
\end{align*}
Here we may take the trace under the integral since it is bounded on $L_1$ and $\|\sigma_y(G)\|_1=\|G\|_1$. By functional calculus for the positive Poisson average and \eqref{eq:Lone-Linfty}, we obtain
\begin{align*}
\|\mathsf P_t^\sigma G\|_p^p
=&\tau_\theta\big((\mathsf P_t^\sigma G)^p\big)\\
\leq&\|\mathsf P_t^\sigma G\|_\infty^{p-1}\tau_\theta(\mathsf P_t^\sigma G)\\
\leq&(A_nt^{-n}\|G\|_1)^{p-1}\|G\|_1\\
=&A_n^{p-1}t^{-n(p-1)}\|G\|_1^p.
\end{align*}
It remains to take the $p$th root on both sides to get \eqref{eq:Lone-Lp}.
\end{proof}

The decay in the last inequality is summable over the dyadic scales larger than a given radius. This enables us to sum the Poisson averages themselves and to use their sum in estimating all the outer truncations at once. We recall that no regularity of the weight will be required.

\begin{proposition}\label{prop:outer}
Let $\mathcal W$ be a family of measurable scalar functions on $\mathbb R^n$ satisfying $|w|\leq1$ almost everywhere for each $w\in\mathcal W$. If $x\in L_1(\mathbb R^n_\theta)\cap L_p(\mathbb R^n_\theta)$ and $B>0$, then
\begin{equation}\label{eq:outer-bound}
\begin{split}
&\Big\|\Big(\int_{u<|y|<v}w(y)K(y)\sigma_y(x) dy\Big)_{w\in\mathcal W,B\leq u<v<\infty}\Big\|_{\mathcal X_p}\\
&\quad\lesssim_{n,p}\|\Omega\|_{L_\infty(\mathbb S^{n-1})}B^{-n(1-\frac1p)}\|x\|_1.
\end{split}
\end{equation}
\end{proposition}

\begin{proof}
Fix $G\in L_1(\mathbb R^n_\theta)_+$. For each integer $k\geq0$, set
$$
s_k:=2^kB\quad\text{and}\quad\beta:=n(1-1/p)>0.
$$
Summing \eqref{eq:Lone-Lp} over the dyadic scales, we obtain
\begin{align*}
\sum_{k=0}^\infty\|\mathsf P_{s_k}^\sigma G\|_p
\leq&A_n^{1-\frac1p}\|G\|_1B^{-\beta}\sum_{k=0}^\infty2^{-k\beta}\\
=&\frac{A_n^{1-\frac1p}}{1-2^{-\beta}}B^{-\beta}\|G\|_1.
\end{align*}
Thus $Q_B(G):=\sum_{k=0}^\infty\mathsf P_{s_k}^\sigma G$ converges absolutely in $L_p$ and satisfies
\begin{equation}\label{eq:Qb}
\|Q_B(G)\|_p\leq\frac{A_n^{1-\frac1p}}{1-2^{-\beta}}B^{-\beta}\|G\|_1.
\end{equation}

Every summand is positive. Since the positive cone is closed, we have
$$
Q_B(G)-\sum_{k=0}^N\mathsf P_{s_k}^\sigma G=\lim_{M\to\infty}\sum_{k=N+1}^M\mathsf P_{s_k}^\sigma G\geq0,
\quad\forall N\geq0.
$$
On the annulus $s\leq |y|<2s$ we have
$$
\mathsf P_s(y)=c_n\frac{s}{(s^2+|y|^2)^{(n+1)/2}}
\geq c_n5^{-(n+1)/2}s^{-n}
\geq c_n5^{-(n+1)/2}|y|^{-n}.
$$
Put $I:=\{(w,u,v):w\in\mathcal W,\ B\leq u<v<\infty\}$ and $W_{\infty}:=\|\Omega\|_{L_\infty(\mathbb S^{n-1})}$. For $x\in L_1\cap L_p$ we denote by $Y(x):=(Y_{w,u,v}(x))_{(w,u,v)\in I}$ the family on the left-hand side of \eqref{eq:outer-bound}.

Consider first $G\in (L_1\cap L_p)_+$. Given $B\leq u<v<\infty$, choose an integer $N\geq0$ such that $v\leq s_{N+1}$. On each annulus $s_k\leq|y|<s_{k+1}$ we combine the preceding lower bound with $|wK|\leq W_{\infty}|y|^{-n}$. It follows that
\begin{align*}
\int_{u<|y|<v}|w(y)K(y)|\sigma_y(G) dy
\leq&W_{\infty}\sum_{k=0}^N\int_{s_k\leq|y|<s_{k+1}}|y|^{-n}\sigma_y(G)dy\\
\leq&C_nW_{\infty}\sum_{k=0}^N\int_{\mathbb R^n}\mathsf P_{s_k}(y)\sigma_y(G)dy\\
=&C_nW_{\infty}\sum_{k=0}^N\mathsf P_{s_k}^\sigma G\\
\leq&C_nW_{\infty}Q_B(G)=:Z.
\end{align*}

These inequalities hold in the operator order since $\sigma_y(G)\geq0$. Both the real and the imaginary parts of the scalar kernel are bounded in modulus by $|wK|$. Hence
$$
-Z\leq\operatorname{Re}Y_{w,u,v}(G)\leq Z
$$
and
$$
-Z\leq\operatorname{Im}Y_{w,u,v}(G)\leq Z.
$$
By \eqref{eq:order-factorization} applied separately to the real and imaginary parts, we have
\begin{align*}
\|Y(G)\|_{\mathcal X_p}
\leq&\|\operatorname{Re}Y(G)\|_{\mathcal X_p}+\|\operatorname{Im}Y(G)\|_{\mathcal X_p}\\
\leq&2\|Z\|_p.
\end{align*}

For general $x\in L_1\cap L_p$, write $x=G_1-G_2+{\rm i}(G_3-G_4)$, where $G_1=(\operatorname{Re}x)_+$, $G_2=(\operatorname{Re}x)_-$, $G_3=(\operatorname{Im}x)_+$ and $G_4=(\operatorname{Im}x)_-$. Then each $G_j$ belongs to $(L_1\cap L_p)_+$ and, in view of $\|x^*\|_1=\|x\|_1$,
$$
\sum_{j=1}^4\|G_j\|_1=\|\operatorname{Re}x\|_1+\|\operatorname{Im}x\|_1\leq2\|x\|_1.
$$
Applying what we have proved to each of the four summands, we deduce from \eqref{eq:Qb} that
\begin{align*}
\|Y(x)\|_{\mathcal X_p}
\leq&\sum_{j=1}^4\|Y(G_j)\|_{\mathcal X_p}\\
\leq&2C_nW_{\infty}\sum_{j=1}^4\|Q_B(G_j)\|_p\\
\leq&C_{n,p}W_{\infty}B^{-\beta}\sum_{j=1}^4\|G_j\|_1\\
\leq&2C_{n,p}W_{\infty}B^{-\beta}\|x\|_1,
\end{align*}
as asserted in \eqref{eq:outer-bound}.
\end{proof}

\subsection{Principal values for fixed coefficients}\label{sec:fixed-phases}

It remains to deal with the singularity at the origin. In view of the cancellation of $K$, the two quantities to estimate are $\sigma_y(z)-z$ and $e(P_a(y))-1$. For $z\in\mathcal S(\mathbb R^n_\theta)$ the former is of first order in the length of the translation. The latter vanishes at least to second order, with a constant depending on the coefficients of the polynomial.

\begin{proof}[Proof of Theorem \ref{thm:general-pv}]
Let $a\in\mathbb R^{\Gamma_D}$ and $z\in\mathcal S(\mathbb R^n_\theta)$ be fixed. For any two positive radii, the first smaller than the second, we have by polar integration
$$
\int_{u<|y|<v}K(y)dy=\int_u^v\frac{dr}{r}\int_{\mathbb S^{n-1}}\Omega(\omega)dS(\omega)=0.
$$
We may therefore subtract the value of the modulated translate at the origin. Writing the difference as a sum of two terms, we obtain
$$
C^\theta_{a;u,v}z=\int_{u<|y|<v}K(y)
\big(e(P_a(y))(\sigma_y(z)-z)+(e(P_a(y))-1)z\big)dy.
$$
For the translation term we integrate \eqref{eq:generator} in $L_p$ from zero to one. This gives
$$
\sigma_y(z)-z=-{\rm i}\sum_{j=1}^n y_j\int_0^1\sigma_{ty}(\partial_jz)dt.
$$
Since translations are isometries, we have
\begin{align*}
\|\sigma_y(z)-z\|_p
\leq&\sum_{j=1}^n |y_j|\int_0^1\|\sigma_{ty}(\partial_jz)\|_pdt\\
=&\sum_{j=1}^n|y_j|\|\partial_jz\|_p\leq|y|\sum_{j=1}^n\|\partial_jz\|_p.
\end{align*}
For the modulation term we use
$$
|e(P_a(y))-1|\leq2\pi|P_a(y)|\leq2\pi\sum_{\alpha\in\Gamma_D}|a_\alpha||y|^{|\alpha|}.
$$
Put $M_z:=\sum_{j=1}^n\|\partial_jz\|_p$. Combining the preceding estimates and integrating in polar coordinates, we get
\begin{align*}
\|C^\theta_{a;u,v}z\|_p
\leq&\int_{u<|y|<v}|K(y)|\big(\|\sigma_y(z)-z\|_p+|e(P_a(y))-1|\|z\|_p\big)dy\\
\leq&\|\Omega\|_{L_1(\mathbb S^{n-1})}\int_u^v\Big(M_z+2\pi\|z\|_p\sum_{\alpha\in\Gamma_D}|a_\alpha|r^{|\alpha|-1}\Big)dr\\
=&\|\Omega\|_{L_1(\mathbb S^{n-1})}\Big((v-u)M_z\\
&\quad+2\pi\|z\|_p\sum_{\alpha\in\Gamma_D}|a_\alpha|
\frac{v^{|\alpha|}-u^{|\alpha|}}{|\alpha|}\Big).
\end{align*}
In particular, for $0<u<v\leq s$ we have
$$
\|C^\theta_{a;u,v}z\|_p
\leq\|\Omega\|_{L_1(\mathbb S^{n-1})}
\Big(sM_z+
2\pi\|z\|_p\sum_{\alpha\in\Gamma_D}\frac{|a_\alpha|s^{|\alpha|}}{|\alpha|}\Big)=:b_{a,z}(s).
$$
For each fixed $a$ we have $b_{a,z}(s)\to0$ as $s\downarrow0$.

On the other hand, it follows from \eqref{eq:outer-bound} with weight $e(P_a)$ that
$$
\|C^\theta_{a;u,v}z\|_p\lesssim_{n,p}W t^{-n(1-\frac1p)}\|z\|_1,\quad\forall t\leq u<v<\infty.
$$
For $u<v$ we adopt the conventions
$$
C^\theta_{a;v,u}:=-C^\theta_{a;u,v}\quad\text{and}\quad C^\theta_{a;u,u}:=0.
$$
Then for $0<\varepsilon,\varepsilon'\leq s<t\leq R,R'$ the common part of the two integrals cancels and we have
$$
C^\theta_{a;\varepsilon,R}z-C^\theta_{a;\varepsilon',R'}z=C^\theta_{a;\varepsilon,\varepsilon'}z+C^\theta_{a;R',R}z.
$$
Applying the inner and outer estimates to these two terms, respectively, we obtain
$$
\|C^\theta_{a;\varepsilon,R}z-C^\theta_{a;\varepsilon',R'}z\|_p\leq b_{a,z}(s)+C_{n,p}Wt^{-n(1-\frac1p)}\|z\|_1\to0
$$
as $s\downarrow0$ and $t\uparrow\infty$.

We have proved the Cauchy criterion on the Schwartz class. To obtain convergence for $x\in L_p$, the bound for a single coordinate in \eqref{eq:qm-main-bound} suffices. Indeed,
\begin{align*}
\|C^\theta_{a;\varepsilon,R}x-C^\theta_{a;\varepsilon',R'}x\|_p
\leq&\|C^\theta_{a;\varepsilon,R}(x-z)\|_p+\|C^\theta_{a;\varepsilon',R'}(x-z)\|_p\\
&\quad+\|C^\theta_{a;\varepsilon,R}z-C^\theta_{a;\varepsilon',R'}z\|_p\\
\leq&2C_{n,D,p}W\|x-z\|_p+b_{a,z}(s)+C_{n,p}Wt^{-n(1-\frac1p)}\|z\|_1.
\end{align*}
For a given Schwartz element the last two terms on the right tend to zero as $s\downarrow0$ and $t\uparrow\infty$. Since we can let $z\to x$ in $L_p$ by density, the Cauchy criterion follows. We denote the resulting limit by $C_a^\theta x$, the coefficient vector $a$ being fixed.

It is worth pointing out that we do not need the convergence to be uniform with respect to the polynomial. In fact, let $F\subset\mathbb R^{\Gamma_D}$ be finite. By the second of the elementary inequalities at the beginning of this section we have, as $k\to\infty$,
$$
\|(C^\theta_{a;1/k,k}x-C_a^\theta x)_{a\in F}\|_{\mathcal X_p}
\leq\sum_{a\in F}\|C^\theta_{a;1/k,k}x-C_a^\theta x\|_p\to0 .
$$
The bound in \eqref{eq:qm-main-bound} is independent of the finite set. Hence
\begin{align*}
\|(C_a^\theta x)_{a\in F}\|_{\mathcal X_p}
=&\lim_{k\to\infty}\|(C^\theta_{a;1/k,k}x)_{a\in F}\|_{\mathcal X_p}\\
\lesssim&_{n,D,p}W\|x\|_p.
\end{align*}
Taking the supremum over finite sets $F$ and using \cite[Proposition 2.1(ii) and Remark 2.4]{JX2007}, we obtain the asserted bound.
\end{proof}

\bigskip

\noindent\textbf{AI statement.} During this research, we used OpenAI's ChatGPT to work through mathematical arguments, organize and draft the manuscript, and edit its \LaTeX{} source. We reviewed its suggestions and revised the arguments and exposition for clarity. We take full responsibility for the accuracy and integrity of the article, including its mathematical arguments and conclusions.

\bigskip

\noindent\textbf{Data availability statement.} This manuscript does not contain any data beyond those presented in the text.

\end{document}